\documentclass[11pt,letterpaper]{amsart}
\usepackage[margin=1in]{geometry}
\usepackage{amsmath,amssymb,amsthm,mathtools}
\usepackage[T1]{fontenc}
\usepackage{microtype}
\usepackage{needspace}
\allowdisplaybreaks
\numberwithin{equation}{section}
\usepackage{hyperref}
\hypersetup{colorlinks=true,linkcolor=blue,filecolor=magenta,urlcolor=cyan,
  pdftitle={A uniform closed formula for local densities of dyadic quadratic lattices},
  pdfauthor={Sungmun Cho, Chul-hee Lee, Jungin Lee}}
\newtheorem{theorem}{Theorem}[section]
\newtheorem{proposition}[theorem]{Proposition}
\newtheorem{lemma}[theorem]{Lemma}
\newtheorem{corollary}[theorem]{Corollary}
\theoremstyle{remark}
\newtheorem{remark}[theorem]{Remark}
\theoremstyle{definition}

\theoremstyle{plain}

\newcommand{\A}{\mathbb A}
\newcommand{\F}{\mathbb F}
\newcommand{\Q}{\mathbb Q}
\newcommand{\Z}{\mathbb Z}
\newcommand{\G}{\underline G}
\newcommand{\Gt}{\widetilde G}
\newcommand{\kb}{\overline\kappa}
\newcommand{\OO}{\mathrm O}

\newcommand{\GL}{\mathrm{GL}}
\newcommand{\Mat}{\operatorname{Mat}}
\newcommand{\End}{\operatorname{End}}
\newcommand{\Hom}{\operatorname{Hom}}
\newcommand{\Spec}{\operatorname{Spec}}
\newcommand{\rank}{\operatorname{rank}}
\newcommand{\rad}{\operatorname{rad}}
\newcommand{\im}{\operatorname{im}}
\newcommand{\red}{\mathrm{red}}
\newcommand{\vb}{\overline V}
\newcommand{\extwedge}{\bigwedge\nolimits}

\title[Local densities of dyadic quadratic lattices]{A uniform closed formula for local densities of dyadic quadratic lattices}
\author[Sungmun Cho]{Sungmun Cho}
\address{Sungmun Cho \\ Department of Mathematics, POSTECH,
Pohang 37673, Republic of Korea}
\email{sungmuncho12@gmail.com}

\author[Chul-hee Lee]{Chul-hee Lee}
\address{Chul-hee Lee \\ Center for Artificial Intelligence and Natural Sciences,
Korea Institute for Advanced Study, Seoul 02455, Republic of Korea}
\email{chlee@kias.re.kr}

\author[Jungin Lee]{Jungin Lee}
\address{Jungin Lee \\ Department of Mathematics, Ajou University,
Suwon 16499, Republic of Korea}
\email{jileemath@ajou.ac.kr}
\thanks{The first author was supported by the National Research
Foundation of Korea (NRF) grant funded by the Korea government
(MSIT) (No.~\mbox{RS-2026-25508638}), by Samsung Science and
Technology Foundation under Project Number \mbox{SSTF-BA2001-04},
and by the Open KIAS Center at Korea Institute for Advanced Study
(KIAS)\@.
The second author was supported by a KIAS Individual Grant
(\mbox{AP067301}) via the Center for Artificial Intelligence and
Natural Sciences at Korea Institute for Advanced Study.
The third author was supported by the National Research
Foundation of Korea (NRF) grants funded by the Korea government
(MSIT) (Nos.~\mbox{RS-2024-00334558} and \mbox{RS-2025-02262988}).
The authors gratefully acknowledge the computational resources
provided by the Center for Advanced Computation (CAC) at KIAS\@.\looseness=-1}

\date{}

\begin{document}

\begin{abstract}
We give a uniform closed formula for the local density of an arbitrary
quadratic lattice over the ring of integers of any finite extension
of $\mathbb{Q}_2$, using O'Meara's lattice invariants from any one Jordan
splitting, together with canonical quadratic spaces over the residue field.
The proof identifies the integral Lie lattice of the associated
smooth integral model and establishes a uniform structure theorem
for its special fiber, proving the first author's conjecture.
Together with the known factors at other places, the formula gives
an explicit evaluation of the Smith--Minkowski--Siegel mass formula
for totally definite quadratic lattices of rank at least two over
totally real number fields.
Our local density formula has also been formalized in Lean.
\end{abstract}

\maketitle

\tableofcontents

\section{Introduction}\label{sec1}

The mass of a genus of totally definite quadratic lattices over a
totally real number field is the sum, over its isometry classes,
of the reciprocals of their automorphism-group orders.
In rank at least two, the Smith--Minkowski--Siegel mass formula
expresses this weighted class number in terms of local densities and
archimedean factors \cite[Theorem~10.20]{GanYu}.
The mass gives a completeness test for class enumerations, including
those obtained by Kneser's neighbor method
\cite[Section~2, following~(2.8), and Sections~3--4]{Voight2023}.
We give a closed formula for the local density of an arbitrary
quadratic lattice over the ring of integers of a finite extension of $\Q_2$,
without a restriction on ramification.

Over $\Z_p$, local density formulas were obtained by Pall for odd $p$
\cite{Pall1965} and Watson for $p=2$ \cite{Watson1976}, and further
developed by Conway and Sloane \cite{ConwaySloane1988}.
The first author proved and extended the Conway--Sloane formula to
finite unramified extensions of $\Q_2$ in \cite{Cho2015}.

For arbitrary dyadic fields, Pfeuffer computed the binary densities
\cite[pp.~103--106]{Pfeuffer1978}.
Formulas for these binary densities in terms of quadratic orders
and bases of norm generators were given by Ikeda and Katsurada
\cite[Appendix~A, Proposition~A.6]{Cho2020} and He
\cite[Theorem~7.8 and Remark~7.9]{He2026}, respectively.
The first author treated unimodular lattices of odd rank at least
three over ramified dyadic fields in
\cite[Theorem~4.6 and Remark~4.7(2)]{Cho}.
Mass formulas for maximal lattices were obtained by Shimura
\cite{Shimura1999} and rederived by Gan, Hanke, and Yu using
Bruhat--Tits theory \cite{GanHankeYu2001}.

For general lattices, Fiori
\cite[Theorem~4.26 and Section~5]{Fiori2014} gave a reduction formula
involving the local densities of modular constituents and a sum over
the constituentwise isometry types of all Jordan splittings.
Splitting off an even unimodular summand of maximal rank reduces
the unimodular case to lattices of rank at most four
\cite[Theorem~4.11]{Fiori2014}.
Wang \cite[Theorems~3.1--3.2]{Wang2017} corrected Fiori's formulas
for the remaining cases of ranks three and four.
Together with the formulas in ranks one and two, these results give
explicit formulas in terms of classical lattice invariants for
unimodular lattices of arbitrary rank
\cite[Propositions~3.4(2) and~3.5; p.~485]{Wang2017}.

Kirschmer \cite[Section~4.4]{Kirschmer2016} gave formulas for the
local factors of unimodular lattices over arbitrary dyadic fields,
with separate expressions according to rank and lattice type.
For arbitrary lattices, his comparison method determines the local
density by successive counts of isometric sublattices and overlattices
along a chain to a norm-maximal lattice
\cite[Proposition~4.3.5 and Remark~6.3.3]{Kirschmer2016}.

Theorem~\ref{thm:intro-density} gives a uniform closed formula for
the local density of an arbitrary quadratic lattice over any finite
extension of $\Q_2$.
We evaluate it directly from any one Jordan splitting, using
O'Meara's lattice invariants and canonical quadratic spaces over
the residue field.
The formula rests on a uniform structure theorem for the special
fibers of the associated smooth integral models
(Theorem~\ref{thm:intro-structure}).
Together with Gan and Yu's formula in odd residue characteristic
\cite[Theorem~7.3]{GanYu}, our formula gives an explicit evaluation of the
Smith--Minkowski--Siegel mass formula for totally definite quadratic
lattices of rank at least two over totally real number fields.
Remarks~\ref{rem:known-density-formulas} and~\ref{rem:kirschmer-comparison}
compare normalizations and specializations.
The latter identifies an error in a rank-four unimodular case of
Kirschmer's formula and an incorrect mass returned by Magma V2.30-1;
the corrected mass agrees with independent neighbor enumerations.

\Needspace{5\baselineskip}
\subsection{Main results}\label{subsec:intro-results}

Let $A$ be the ring of integers of a finite extension $F/\Q_2$, with
uniformizer $\pi$, residue field $\kappa=\F_q$, and $e=v_\pi(2)$.
Let $L$ be a free $A$-module of rank $n\ge1$ with a symmetric
bilinear form $h:L\times L\to A$, nondegenerate on $V=L\otimes_A F$.
Write $h(x)=h(x,x)$ for the associated quadratic form.
Fix an $A$-basis of $L$ and let $\delta$ be the Gram matrix of $h$.
Put $G=\OO(V,h)$ and $d=\dim G=n(n-1)/2$.
As in \cite[p.~3871]{Cho}, the local density is
\begin{equation}\label{eq:bilinear-density-definition}
\beta_L=\frac12\lim_{r\to\infty}q^{-rd}
\#\left\{X\in\Mat_n(A/\pi^rA):
 X^t\delta X\equiv\delta\pmod{\pi^r}\right\}.
\end{equation}

Gan and Yu \cite{GanYu} introduced an approach to local densities
based on smoothening naive integral isometry schemes and comparing
volume forms. They constructed smooth integral models explicitly for
classical isometry groups in odd residue characteristic.
The first author later constructed these models uniformly in
arbitrary residue characteristic \cite[Theorem~3.22]{Cho}.
Let $\G$ be the resulting smooth integral model of $G$ attached to $L$,
with special fiber $\Gt=\G_\kappa$.
Theorem~3.25 of \cite{Cho} gives
\begin{equation}\label{eq:smooth-model-density}
\beta_L=\tfrac12q^{N-d}\#\Gt(\kappa),
\end{equation}
where $N$ is the integer obtained by comparing the volume form defining
the local density with the canonical volume form on $\G$.

The canonical lattices $A_i,B_i\subset L$ of
\cite[Section~4.8]{Cho} define nondegenerate quadratic spaces
$(\vb_i,\overline Q_i)$ over $\kappa$, with $\overline Q_i$
induced by $h/(2\pi^i)$, and a morphism
$\varphi:\Gt\to H=\prod_iH_i$, where
$H_i=\OO(\vb_i,\overline Q_i)_{\red}$.
The construction is recalled in Section~\ref{sec2}; only finitely
many $\vb_i$ are nonzero. Put $U=(\ker\varphi)_{\red}$.
Conjecture~4.10 of \cite{Cho} asserts that $\varphi$ is surjective
and that $U$ is unipotent with constant component group.
We prove the conjecture and evaluate all the factors in
\eqref{eq:smooth-model-density}.

\begin{theorem}[Propositions~\ref{prop5a}--\ref{prop5b} and Theorem~\ref{thm1a}]
\label{thm:intro-structure}
The morphism $\varphi$ is smooth and surjective. Its kernel $U$ is
unipotent, with $\pi_0(U)\simeq(\Z/2\Z)^\beta_\kappa$ for some $\beta\ge0$.
As $\kappa$-varieties,
$U\simeq\A^{d-\dim H}_\kappa\times(\Z/2\Z)^\beta_\kappa$.
For every finite extension $\kappa'/\kappa$, the map
$\Gt(\kappa')\to H(\kappa')$ is surjective.
\end{theorem}

Here $(\Z/2\Z)^\beta_\kappa$ denotes the constant group scheme.
Surjectivity on $\kappa$-points and the description of $U$ give
$\#\Gt(\kappa)=2^\beta q^{d-\dim H}\prod_i\#H_i(\kappa)$.
Thus \eqref{eq:smooth-model-density} reduces the density calculation
to $N$, $\beta$, and the orders of $H_i(\kappa)$.
Theorems~\ref{thm:volume-exponent} and~\ref{thm:exact-component-order}
express the two exponents in terms of O'Meara's lattice invariants
\cite[Sections~63A, 93A, and~93E]{OMeara}.
The formula for $N$ uses the fundamental norm, weight, and ideal
exponents; the formula for $\beta$ uses norm groups, weights, and
quadratic defects associated to the Jordan constituents.
Both formulas apply to any Jordan splitting, with values independent
of that choice. Moreover, for fixed $A$ and $\pi$, the density is
determined by the Jordan scales and ranks, together with the reductions
modulo $4A$ of the unimodular Gram matrices of the rescaled constituents
(Remark~\ref{rem:finite-input}).

For a nonzero $\vb_i$, put $r_i=\lfloor\dim\vb_i/2\rfloor$.
Let $\mathcal I_{\mathrm{ev}}$ and $\mathcal I_{\mathrm{odd}}$
index the nonzero $\vb_i$ of even and odd dimension, respectively.
For $i\in\mathcal I_{\mathrm{ev}}$, let $\varepsilon_i$ be $1$ or $-1$
according as $(\vb_i,\overline Q_i)$ is split or nonsplit.
Set $P_a(q)=\prod_{j=1}^a(1-q^{-2j})$, with $P_0(q)=1$.

\begin{theorem}[Theorem~\ref{thm:local-density-invariants}]
\label{thm:intro-density}
With $N$ and $\beta$ as in Theorems~\ref{thm:volume-exponent}
and~\ref{thm:exact-component-order}, the local density is
\begin{equation}\label{eq:intro-density}
\beta_L=2^{\beta+\#\mathcal I_{\mathrm{ev}}-1}q^N
\prod_{i\in\mathcal I_{\mathrm{ev}}}
 (1-\varepsilon_iq^{-r_i})P_{r_i-1}(q)
\prod_{i\in\mathcal I_{\mathrm{odd}}}P_{r_i}(q).
\end{equation}
\end{theorem}

Theorem~\ref{thm:intro-density} has been formalized in Lean with the
density defined by \eqref{eq:bilinear-density-definition}.
The accompanying development includes Gan and Yu's local density
formula for symmetric bilinear lattices in odd residue characteristic
\cite[Theorem~7.3]{GanYu}.
It also includes their mass formula \cite[Theorem~10.20]{GanYu} for
totally positive definite quadratic lattices of rank at least three
over totally real number fields;
see \url{https://github.com/chlee-0/formalization-local-density-and-mass-formulas}.

\subsection{The method}\label{subsec:intro-method}

Our method uses the canonical lattices $B_i$ to construct integral
factors and smooth families of isometries of $L$.
These constructions prove smoothness and surjectivity of $\varphi$,
describe the components of $\Gt$, and identify the integral Lie
lattice of $\G$.
Unramified descent and finite Gauss sums determine all relations among
the reflection generators of $\pi_0(U)$.

For an integral isometry $g$, Wall's reconstruction and factorization
\cite[Theorems~11.33 and~11.36]{Taylor} give factors over $F$.
We use the divisibility of the Wall form on $(I-g)L$ to choose one or
two vectors in a suitable $B_i$ whose Wall matrix becomes unimodular
after division by $\pi^i$.
The reconstructed factor then preserves $L$, and iteration expresses
$g$ as a product of reflections $r_v$, with $\rank_F(I-r_v)=1$,
and isometries $u$, with $\rank_F(I-u)=2$
(Proposition~\ref{prop:integral-factorization}).

We place these factors in smooth $A$-families with geometrically
connected special fibers and lift these families to $\G$ by the
universal property of smoothening.
For each rank-two factor $u$, its family contains $I$.
Thus the component group is generated by the common component classes
$c_i$ of the reflection families, indexed by the nonzero $\vb_i$.
Conjugation preserves each reflection family, and each contains a
reflection defined over $A$.
Hence the $c_i$ are central, satisfy $c_i^2=1$, and are fixed by
Frobenius, so $\pi_0(\Gt)$ is a constant elementary abelian
$2$-group (Theorem~\ref{thm4a}).

The reflection family attached to $B_i$ acts trivially on $\vb_j$
for $j\ne i$.
Differentiating after translation to $I$ proves surjectivity of
$d\varphi_I$, while the reflection images generate $\pi_0(H)$.
Together these prove that $\varphi$ is smooth and surjective.
A cyclic subgroup of odd prime order in $U(\kb)$ would lift, after
an unramified extension, to integral isometries whose eigensublattices
force a nontrivial action on some $\vb_i$.
This contradiction proves that $U$ is unipotent
(Propositions~\ref{prop5a} and~\ref{prop5b}).
The injection $\pi_0(U)\hookrightarrow\pi_0(\Gt)$ in
Proposition~\ref{prop5c} gives constancy of $\pi_0(U)$,
proving the conjecture.

Under the natural isomorphism
$\extwedge_F^2V\simeq\mathfrak{so}(V,h)$, the integral Lie lattice
of $\G$ is $\sum_{i\ge0}\pi^{-i}\extwedge_A^2B_i$
(Proposition~\ref{prop:integral-lie-lattice}).
Tangent directions to smooth families give one inclusion;
differentiating a local integral factorization of the universal
isometry gives the other.
Volume comparison reduces $N$ to the determinant of this lattice;
an exterior-square filtration computes its valuation from
$\operatorname{length}_A(A_i/B_i)$ and the Jordan ranks and scales
(Section~\ref{subsec:determinant-formula}).
The fundamental norm and weight exponents give these lengths at the
Jordan scales, while O'Meara's fundamental ideals $\mathfrak f_i$ in
\eqref{eq:jordan-fundamental-ideal} determine their minima between
consecutive scales.
Summing the filtration contributions gives the closed formula for $N$
(Theorem~\ref{thm:volume-exponent}).

To compute $\beta$, we determine all relations among the $c_i$ with
$i\in\mathcal I_{\mathrm{odd}}$.
Rescaling reflection vectors gives $c_i=c_{i+2}$ at indices specified
by the norm groups of $A_{i+1}$, defining a graph on
$\mathcal I_{\mathrm{odd}}$.
A relation not generated by these equalities would, by unramified
descent, give an integral isometry between $L$ enlarged by suitable
hyperbolic planes and the lattice obtained by replacing these planes
with their unramified quadratic twists.
The norm-group condition at a suitable endpoint gives a primitive
character for which the Gauss sum of $L$ is nonzero
(Section~\ref{subsec:beta-component-relations}).
The two enlarged lattices then have opposite nonzero Gauss sums,
contradicting isometry invariance
(Proposition~\ref{prop:beta-all-relations}).
Thus $\beta$ is the number of connected components of this graph.
Its vertices and edges are determined by Jordan invariants
(Theorem~\ref{thm:exact-component-order}).

\medskip
\noindent\textbf{Organization.}
Section~\ref{sec2} recalls the canonical lattices and smooth integral model.
Sections~\ref{sec3}--\ref{sec5} prove Theorem~\ref{thm:intro-structure}.
Sections~\ref{sec:volume-exponent} and~\ref{sec:exact-component-order}
express $N$ and $\beta$, respectively, in terms of lattice invariants.
Section~\ref{sec:local-density} evaluates the residual factors and
deduces the local density formula.

\medskip
\noindent\textbf{Acknowledgments.}
The first author is deeply grateful to his doctoral advisor,
Professor Jiu-Kang Yu, and to his academic grandfather,
the late Professor Benedict Gross, for their guidance and generous
support of his work on local densities.
The problem studied in \cite{Cho2015} was proposed by Professor Yu
as a topic for the first author's doctoral thesis.
The present paper resolves the problem over arbitrary dyadic fields.
He also expresses his heartfelt gratitude to Professors Wee Teck Gan,
Tamotsu Ikeda, Hidenori Katsurada, and Chia-Fu Yu for their guidance
and encouragement.

The second author is grateful to his doctoral advisor,
Professor Richard Borcherds, who first introduced him to the subject
and its subtleties by sharing a memorable anecdote about finding
an error in the mass tables in an earlier edition of Conway and
Sloane's book.

\section{Quadratic lattices and smooth integral models}\label{sec2}

\subsection{Quadratic lattices and canonical quotients}\label{subsec:notation}
\label{subsec:canonical-lattices}\label{subsec:canonical-quotient}

Retain the notation of Section~\ref{subsec:intro-results}.
We use column vectors and write $M^{-t}=(M^{-1})^t$
for an invertible matrix $M$.
For a nonzero quadratic $A$-lattice $M$ whose form is nondegenerate on
$M\otimes_A F$, define its \emph{scale} $\mathfrak sM$ and \emph{norm ideal}
$\mathfrak nM$ to be the fractional ideals generated by $h(x,y)$
and $h(x)$, respectively, for $x,y\in M$
\cite[Section~82E, pp.~227--228]{OMeara}.
We call $M$ $\pi^s$-modular if the form $\pi^{-s}h$
has an invertible Gram matrix over $A$; then
$\mathfrak sM=\pi^sA$
\cite[Section~82G and Proposition~82:13]{OMeara}.
Choose a Jordan splitting $L=\perp_{i\ge0}L_i$,
where each $L_i$ is zero or $\pi^i$-modular, and put
$n_i=\rank_A L_i$ \cite[Section~91C]{OMeara}.
The ranks $n_i$ are independent of the splitting
\cite[Theorem~91:9]{OMeara}.
Write $\mathcal S=\{i\ge0:n_i>0\}=\{s_1<\cdots<s_t\}$.
For an integer $a\ge0$, \eqref{eq:bilinear-density-definition} shows
that replacing $h$ by $\pi^a h$ multiplies the density by
$q^{a n(n+1)/2}$.

For smooth algebraic groups, a superscript $\circ$ denotes the
identity component and $\pi_0$ the quotient group scheme by that component.

To describe the canonical quotients of $L$, we recall the lattices
of \cite[Section~4.8]{Cho}. For $i\ge0$, set
\begin{equation}\label{eq1a}
A_i=\{x\in L:h(x,L)\subset\pi^i A\},\qquad B_i=\{x\in A_i:h(x)\in2\pi^i A\}.
\end{equation}
By \eqref{eq1a}, the quadratic polynomial and pairing
\begin{equation}\label{eq2d}
B_i\longrightarrow A, x\longmapsto\frac{h(x)}{2\pi^i},\qquad L\times B_i\longrightarrow A, (x,y)\longmapsto\frac{h(x,y)}{\pi^i}
\end{equation}
are integral. Let $\overline Q_i$ and $\overline\Lambda_i$ denote the
reductions on $B_i/\pi B_i$ of this polynomial and its polar form,
respectively. For $\bar x=x+\pi B_i$ and $\bar y=y+\pi B_i$, we have
\begin{equation}\label{eq2f}
\overline\Lambda_i(\bar x,\bar y) =\overline Q_i(\bar x+\bar y)-\overline Q_i(\bar x)-\overline Q_i(\bar y) =\frac{h(x,y)}{\pi^i}\bmod\pi.
\end{equation}

The quadratic radical of $\overline Q_i$ consists of the vectors
$\bar z$ such that $\overline Q_i(\bar z)=0$ and
$\overline\Lambda_i(\bar z,\bar x)=0$ for every $\bar x\in B_i/\pi B_i$.
We call a quadratic form \emph{nondegenerate} if its quadratic radical is zero.
Define $Z_i\subset B_i$ and the canonical quadratic space $\vb_i$ by
\begin{equation}\label{eq:canonical-quadratic-quotient}
Z_i/\pi B_i=\rad(\overline Q_i),\qquad \vb_i=B_i/Z_i.
\end{equation}
We use the same notation for the forms induced on $\vb_i$.
For another quadratic lattice $M$, we write $B_i(M)$, $\vb_i(M)$,
and similarly for the other canonical objects.
The definition \eqref{eq:canonical-quadratic-quotient} gives
\begin{equation}\label{eq2b}
z\in A_i,\quad h(z)\in2\pi^{i+1}A,\quad
h(z,B_i)\subset\pi^{i+1}A
\quad\Longleftrightarrow\quad z\in Z_i.
\end{equation}
The definitions in \eqref{eq1a} give
$\pi A_i\subset A_{i+1}\subset A_i$ and
$\pi B_i\subset B_{i+1}\subset B_i$.
For the chosen Jordan splitting, \eqref{eq1a} and modularity give
\begin{equation}\label{eq:canonical-lattice-jordan}
A_i=\perp_{j\ge0}\pi^{\max\{0,i-j\}}L_j.
\end{equation}
Set $\mathcal I=\{i\ge0:\vb_i\ne0\}$.
If $i>s_t+e$, then \eqref{eq:canonical-lattice-jordan} gives
$h(A_i,A_i)\subset\pi^{2i-s_t}A\subset2\pi^{i+1}A$.
Hence $B_i=A_i$, $\overline Q_i=0$, and $\vb_i=0$, so
$\mathcal I\subset\{0,\ldots,s_t+e\}$.

Put $H_i=\OO(\vb_i,\overline Q_i)_{\red}$ and $H=\prod_{i\ge0}H_i$.
The canonical actions induce
\begin{equation}\label{eq1b}
\varphi=\prod_i\varphi_i:\Gt\longrightarrow H,
\qquad U=(\ker\varphi)_{\red}.
\end{equation}
Since $\Gt$ is reduced, the morphism of \cite[Proposition~4.9]{Cho}
factors through $H$ without changing its scheme-theoretic kernel
or surjectivity. This gives an equivalent formulation of
\cite[Conjecture~4.10]{Cho}.

\subsection{Smoothening and unramified base change}\label{subsec2a}

By \cite[Theorem~3.22]{Cho}, $\G$ is smooth affine of finite type
with generic fiber $G$. Let $\mathcal G$ be the naive integral
isometry scheme, defined by $\mathcal G(R)=\OO(L\otimes_A R,h)$
for every $A$-algebra $R$. Then
\begin{equation}\label{eq2c}
\G(A')=\mathcal G(A')=\OO(L\otimes_A A',h)
\end{equation}
for every finite \'etale $A$-algebra $A'$.

By \cite[Section~7.1, Theorem~5]{BLR}, there is a smooth
$A$-group scheme $\mathcal G^{\mathrm{sm}}$ of finite type with
generic fiber $G$ and a morphism
$\mathcal G^{\mathrm{sm}}\to\mathcal G$ inducing the identity on $G$.
$\mathcal G^{\mathrm{sm}}$ is affine, since it is obtained
from the affine scheme $\mathcal G$ by dilatations
\cite[Section~3.2, p.~63]{BLR}.
Since $\mathcal G^{\mathrm{sm}}(R)=\mathcal G(R)=\G(R)$ for every
\'etale $A$-algebra $R$, the uniqueness assertion of
\cite[Theorem~3.1]{Cho} identifies $\mathcal G^{\mathrm{sm}}$ with
$\G$ through the identity on $G$, compatibly with their maps to
$\mathcal G$.
The universal property of $\mathcal G^{\mathrm{sm}}\to\mathcal G$
therefore gives, for every smooth $A$-scheme $X$ of finite type,
a bijection induced by composition with $\G\to\mathcal G$:
\begin{equation}\label{eq2a}
\Hom_A(X,\G)\xrightarrow{\ \sim\ }\Hom_A(X,\mathcal G).
\end{equation}

The quotient $\Gt\to\pi_0(\Gt)$ is faithfully flat with finite \'etale
target, and its formation commutes with extension of the base field
\cite[Proposition~2.37]{Milne}.
Put $\Pi=\pi_0(\Gt_{\kb})(\kb)$.
For a finite unramified extension $A'/A$ with residue field
$\kappa'\subset\kb$, let $\bar g\in\Gt(\kappa')$ be the reduction
of $g\in\OO(L\otimes_A A',h)$ under \eqref{eq2c}, and let
$[g]\in\Pi$ be its geometric component.
Each element of $\Pi$ has a representative in $\Gt(\kappa')$
for some finite extension $\kappa'/\kappa$.
For the corresponding finite unramified extension $A'/A$,
smoothness and Hensel's lemma lift this representative to $\G(A')$
\cite[Section~2.3, Proposition~5]{BLR}.
For each finite extension $\kappa'/\kappa$ in $\kb$, let
$\operatorname{Frob}_{\kappa'}\in\operatorname{Gal}(\kb/\kappa')$
be the arithmetic Frobenius $x\mapsto x^{\#\kappa'}$.

\begin{lemma}[Connected families]\label{rem:connected-family}
Let $X$ be smooth of finite type over $A$, with $X_{\kb}$ connected,
and let $f:X\to\mathcal G$ be an $A$-morphism.
Then $[f(x)]=[f(y)]$ for all $x,y\in X(A')$ and every finite
unramified extension $A'/A$; these classes are trivial if
$f(x_0)=I$ for some $x_0\in X(A)$.
\end{lemma}

\begin{proof}
By \eqref{eq2a}, $f$ lifts to $\G$.
The induced morphism $X_{\kb}\to\pi_0(\Gt_{\kb})$
is constant because $X_{\kb}$ is connected and the target is
finite and discrete.
\end{proof}

The formation of $\G$, $(\vb_i,\overline Q_i)$, and $\varphi$
commutes with finite unramified base change
\cite[Proposition~4.9 and Remark~4.11]{Cho}.
For such $A'/A$, let $A_i'$ and $B_i'$ be defined by
\eqref{eq1a} for $L\otimes_A A'$.
The pairing condition gives $A_i'=A_i\otimes_A A'$.
Since $B_i'$ is $\operatorname{Gal}(A'/A)$-stable with fixed submodule
$B_i$, Galois descent gives $B_i'=B_i\otimes_A A'$
\cite[proof of Theorem~3.6]{Cho}.

\part{Structure of the special fiber}\label{part:special-fiber}\label{part:smooth-models}

\section{Integral factorization by Wall forms}\label{sec3}

For $g\in\OO(L,h)$, we use Wall's parametrization and factorization
over $F$ \cite[Theorems~11.33 and~11.36]{Taylor}, working on the
image lattice $(I-g)L$ to obtain integral factors defined by
vectors in the canonical lattices $B_i$.
O'Meara and Pollak proved generation by integral reflections and
Eichler transformations when $e=1$ \cite[Theorem~8.2]{OP1965}
or $L$ is unimodular \cite[p.~171]{OP1966}.
Xu \cite[Theorem~2.1]{Xu1995} obtained the same generation statement
when the spinor norm image of the determinant-one subgroup is a
proper subgroup of $F^\times/F^{\times2}$.

\subsection{The form on the image lattice}\label{subsec:wall-form}

For $v\in V$ with $h(v)\ne0$, the reflection
$r_v(x)=x-2h(x,v)v/h(v)$ is \emph{integral} if $r_v(L)=L$.
For $g\in\OO(L,h)$, we use the transpose
$\chi_g:(I-g)V\times(I-g)V\to F$ of Taylor's Wall form
\cite[(11.31)]{Taylor}, taking $Q(x)=h(x)/2$ and polar form $h$:
\begin{equation}\label{eq3a}
\chi_g((I-g)x,(I-g)y)=h((I-g)x,y),\qquad x,y\in V.
\end{equation}
The form $\chi_g$ is well-defined and nondegenerate
\cite[Theorem~11.32]{Taylor}.
It satisfies
\begin{equation}\label{eq3b}
\chi_g(v,w)+\chi_g(w,v)=h(v,w),\qquad
2\chi_g(v,v)=h(v)\qquad(v,w\in (I-g)V).
\end{equation}
On $(I-g)L$, equation~\eqref{eq3a} gives
\begin{equation}\label{eq3c}
\chi_g(v,(I-g)L)=h(v,L)\subset A\qquad(v\in(I-g)L),
\end{equation}
where the equality is an equality of $A$-ideals.
For $g\ne I$, let $\pi^sA$, $s\ge0$, be the nonzero ideal generated by
the values of $\chi_g$ on $(I-g)L$.

\begin{samepage}
\begin{lemma}\label{lem3c}
At least one of the following cases occurs, with the convention $v_\pi(0)=+\infty$.
\begin{enumerate}
\item[(i)] There is $v\in(I-g)L$ with $v_\pi(\chi_g(v,v))=s$.
Then $v\in B_s$ and $h(v)/(2\pi^s)\in A^\times$.
\item[(ii)] There are $v,w\in(I-g)L\cap B_s$ such that
\begin{equation}\label{eq3i}
E=\pi^{-s}
\begin{pmatrix}
\chi_g(v,v)&\chi_g(v,w)\\
\chi_g(w,v)&\chi_g(w,w)
\end{pmatrix}
=\begin{pmatrix}a_0&c_0\\d_0&b_0\end{pmatrix}\in\GL_2(A),
\end{equation}
where $a_0,b_0,c_0+d_0\in\pi A$ and $c_0,d_0\in A^\times$.
\end{enumerate}
\end{lemma}
\end{samepage}

\begin{proof}
If $v_\pi(\chi_g(v,v))=s$, equations~\eqref{eq3b}--\eqref{eq3c}
give $h(v,L)\subset\pi^sA$ and
$h(v)/(2\pi^s)=\pi^{-s}\chi_g(v,v)\in A^\times$.
Thus $v\in B_s$.

Otherwise $\chi_g(z,z)\in\pi^{s+1}A$ for every $z\in(I-g)L$.
Choose $v,w\in(I-g)L$ with $v_\pi(\chi_g(v,w))=s$.
In \eqref{eq3i}, we have $a_0,b_0\in\pi A$ and $c_0\in A^\times$.
Since $a_0+b_0+c_0+d_0=\pi^{-s}\chi_g(v+w,v+w)\in\pi A$,
we have $d_0\equiv-c_0\pmod\pi$ and
$\det E\equiv c_0^2\not\equiv0\pmod\pi$.
Equations~\eqref{eq3b}--\eqref{eq3c} give
$h(v),h(w)\in2\pi^{s+1}A$ and $h(v,L),h(w,L)\subset\pi^sA$,
so $v,w\in B_s$.
\end{proof}

\subsection{Construction of integral factors}\label{subsec:integral-factorization}

Choose the vector $v$ or the pair $v,w$ of Lemma~\ref{lem3c}, and write
$v_1=v$ in case \textup{(i)} and $(v_1,v_2)=(v,w)$ in case \textup{(ii)}.
With $j=1$ or $2$, respectively, we have
\begin{equation}\label{eq3d}
(\chi_g(v_a,v_b))_{1\le a,b\le j}=\pi^s E,
\qquad E\in\GL_j(A).
\end{equation}
The vectors are $F$-linearly independent, since the pairing matrix in
\eqref{eq3d} is invertible over $F$.
Set $Z=(v_1\ \cdots\ v_j)\in\Mat_{n\times j}(A)$.
Write
\begin{equation}\label{eq:column-images}
\im Z:=\sum_{a=1}^jAv_a\subset (I-g)L,\qquad
\im_F Z:=\sum_{a=1}^jFv_a\subset (I-g)V.
\end{equation}
By \eqref{eq3c}, $h(v_a,L)=\chi_g(v_a,(I-g)L)\subset\pi^sA$, so
\begin{equation}\label{eq3e}
Y:=\pi^{-s}Z^t\delta\in\Mat_{j\times n}(A),\qquad
YZ=E+E^t,
\end{equation}
where the second identity follows from \eqref{eq3b}.
By \eqref{eq3d}, the restriction of $\chi_g$ to $\im_F Z$ is
nondegenerate and defines a unique $F$-linear endomorphism $u$ of $V$ by
\begin{equation}\label{eq:wall-reconstruction}
(I-u)x\in\im_F Z,\qquad \chi_g(w,(I-u)x)=h(w,x)
\end{equation}
for all $x\in V$ and $w\in\im_F Z$.
This is Wall's reconstruction
\cite[Theorem~1.1.2, equation~(1.1.5)]{Wall1963}, applied to the
transpose of the restricted form; see also
\cite[proof of Theorem~11.33]{Taylor}.

\begin{lemma}\label{lem3b}
The endomorphism $u$ defined by \eqref{eq:wall-reconstruction} is an integral
isometry of $(L,h)$, with
\begin{equation}\label{eq3f}
u=I-ZE^{-1}Y=I-\pi^{-s}ZE^{-1}Z^t\delta,
\qquad u^{-1}=I-ZE^{-t}Y,
\end{equation}
and satisfies
\begin{equation}\label{eq3g}
\rank_F(I-u)=j,\qquad
\rank_F(I-u^{-1}g)=\rank_F(I-g)-j.
\end{equation}
\end{lemma}

\begin{proof}
For $x\in V$, $ZE^{-1}Yx$ lies in $\im_F Z$ and satisfies
$\chi_g(Z\boldsymbol\lambda,ZE^{-1}Yx)
=\pi^s\boldsymbol\lambda^tEE^{-1}Yx=h(Z\boldsymbol\lambda,x)$
for all $\boldsymbol\lambda\in F^j$, by \eqref{eq3d}--\eqref{eq3e}.
Uniqueness in \eqref{eq:wall-reconstruction} therefore gives $u=I-ZE^{-1}Y$.
The matrices in \eqref{eq3f} are integral.
After extending scalars from $A$ to an $A$-algebra $R$, let
$C\in\GL_j(R)$ and $t\in R$ satisfy $C+C^t=tYZ$.
Put $U_t=I-tZC^{-1}Y$ and $U_t^*=I-tZC^{-t}Y$. Then
\begin{equation}\label{eq:wall-matrix-identity}
U_tU_t^*=I-tZC^{-1}(C+C^t-tYZ)C^{-t}Y=I,
\qquad U_t^t\delta=\delta U_t^*.
\end{equation}
Taking $R=A$, $C=E$, and $t=1$ proves the formula for $u^{-1}$
in \eqref{eq3f} and shows that $u$ is an isometry.

Put $W=(I-g)V$ and $W_1=\im_F Z$.
The nondegenerate restriction of $\chi_g$ to $W_1$ defines an
$F$-linear projection $p:W\to W_1$ by
$\chi_g(w,pz)=\chi_g(w,z)$ for $w\in W_1$ and $z\in W$.
Equations~\eqref{eq3a} and~\eqref{eq:wall-reconstruction} give
\[
p(I-g)=I-u,\qquad
I-u^{-1}g=u^{-1}(I_W-p)(I-g).
\]
Since $I-g$ maps onto $W$ and $u$ is invertible, the two identities
give the ranks $j$ and $\dim_F W-j$, respectively, proving
\eqref{eq3g}.
\end{proof}

For $j=1$, $Z=(v)$ gives
$u(x)=x-h(v,x)v/\chi_g(v,v)=r_v(x)$.

\begin{samepage}
\begin{proposition}
Every\label{prop:integral-factorization} $g\in\OO(L,h)$ admits a factorization $g=u_1\cdots u_m$ with
$m\ge0$ and $u_k\in\OO(L,h)$, in which each factor is either
\begin{enumerate}
\item[(i)] a reflection $r_v$ with $v\in B_i$ and $h(v)/(2\pi^i)\in A^\times$ for some $i\ge0$; or
\item[(ii)] an isometry $u$ given by \eqref{eq3f}, with $Z=(v\ w)$
and $E$ as in Lemma~\ref{lem3c}\textup{(ii)}.
\end{enumerate}
\end{proposition}
\end{samepage}

\begin{proof}
For $g\ne I$, choose the vector $v$ or the pair $v,w$ of
Lemma~\ref{lem3c} and define $u$ by \eqref{eq:wall-reconstruction}.
Lemma~\ref{lem3b} gives $g=ug_1$, where $g_1=u^{-1}g\in\OO(L,h)$
and $\rank_F(I-g_1)=\rank_F(I-g)-j$ for $j\in\{1,2\}$.
Induction proves the assertion, with the empty product when $g=I$.
\end{proof}

\section{Connected families and the component group}\label{sec4}

We use connected families to determine the component classes of the
factors in Proposition~\ref{prop:integral-factorization}.

\begin{lemma}\label{lem3d}
In case \textup{(ii)} of Lemma~\ref{lem3c}, let $u$ be the factor
in \eqref{eq3f}. There exist a smooth affine $A$-scheme $X$ of finite
type with $X_\kappa\simeq\A^1_\kappa$, a morphism
$\widehat\gamma:X\to\G$, and points $x_0,x_1\in X(A)$ such that
$\widehat\gamma(x_0)=I$ and $\widehat\gamma(x_1)=u$ under
\eqref{eq2c}. In particular, $[u]=1$.
\end{lemma}

\begin{proof}
Retain $E,Z,Y$ from \eqref{eq3i} and \eqref{eq3e}. Set
\[
J=\begin{pmatrix}0&c_0\\-c_0&0\end{pmatrix},\qquad
E(t)=J+t(E-J),\qquad f(t)=\det E(t).
\]
Since $E-J\in\pi\Mat_2(A)$ and $J^t=-J$,
$\bar f(t)=\bar c_0^{\,2}\in\kappa^\times$ and
$E(t)+E(t)^t=tYZ$.
Thus $X=\Spec A[t,f(t)^{-1}]$ is smooth affine with
$X_\kappa\simeq\A^1_\kappa$, and $0,1\in X(A)$.
The identity \eqref{eq:wall-matrix-identity}, with $C=E(t)$, shows that
$u_t=I-tZE(t)^{-1}Y$ defines a morphism $X\to\mathcal G$,
with $u_0=I$ and $u_1=u$. It lifts uniquely to $\G$ by \eqref{eq2a}.
Lemma~\ref{rem:connected-family} gives $[u]=1$.
\end{proof}

\begin{corollary}\label{prop3a}
The group $\Pi$ is generated by the classes $[r_v]$ with
$v\in B_i\otimes_A A'$ and $h(v)/(2\pi^i)\in(A')^\times$,
where $i\in\mathcal I$ and $A'/A$ ranges over finite unramified extensions.
\end{corollary}

\begin{proof}
For each representative $g\in\G(A')$ described in the paragraph
preceding Lemma~\ref{rem:connected-family}, apply
Proposition~\ref{prop:integral-factorization} over $A'$.
The factors of type \textup{(ii)} have trivial class by
Lemma~\ref{lem3d}; the remaining reflection vectors have nonzero
$\overline Q_i$-value after reduction, so $i\in\mathcal I$.
\end{proof}

For $i\in\mathcal I$, let
$\mathbb V_A(B_i)=\Spec\operatorname{Sym}_A(B_i^\vee)$ be the affine
space of $B_i$, where $B_i^\vee=\Hom_A(B_i,A)$.

\begin{samepage}
\begin{proposition}
For\label{prop4a} $i\in\mathcal I$, let
$\mathcal R_i\subset\mathbb V_A(B_i)$ be the principal open subscheme
$D\bigl(h/(2\pi^i)\bigr)$.
Then $\mathcal R_i(A)\ne\varnothing$, and there is an $A$-morphism
$\mathcal R_i\to\G$ inducing $w\mapsto r_w$ on $A'$-points for every
finite unramified extension $A'/A$, under \eqref{eq2c}.
The reductions of these reflections have a common geometric component
class $c_i\in Z(\Pi)$ satisfying $c_i^2=1$ and
$\operatorname{Frob}_\kappa(c_i)=c_i$.
\end{proposition}
\end{samepage}

\begin{proof}
The scheme $\mathcal R_i$ is smooth affine of finite type over $A$,
being a principal open subscheme of
$\mathbb V_A(B_i)\simeq\A^n_A$.
Since $i\in\mathcal I$, the space $\vb_i$ is nonzero and has zero
quadratic radical. Thus we may choose $w_i\in B_i$ whose image in
$\vb_i$ has nonzero $\overline Q_i$-value; then
$w_i\in\mathcal R_i(A)$.
The special fiber is a nonempty open subscheme
$D(\overline Q_i)\subset\A^n_\kappa$, hence geometrically integral.

Let $R$ be the coordinate ring of $\mathcal R_i$, and let
$w\in B_i\otimes_A R$ be the universal vector corresponding to
the open immersion $\mathcal R_i\hookrightarrow\mathbb V_A(B_i)$.
Since $R$ is $A$-flat, we view $w$ as an element of $L\otimes_A R$.
Over $R[1/\pi]$, the reflection formula of
Section~\ref{subsec:wall-form} gives
\begin{equation}\label{eq4a}
r_w(x)=x-\frac{h(x,w)/\pi^i}{h(w)/(2\pi^i)}w
\qquad(x\in L\otimes_A R).
\end{equation}
The pairing in \eqref{eq2d} and the unit $h(w)/(2\pi^i)\in R^\times$
show that $r_w$ maps $L\otimes_A R$ into itself.
The identities $r_w^2=I$ and $h(r_wx,r_wy)=h(x,y)$ hold over
$R[1/\pi]$, hence over $R$ by flatness.
Thus \eqref{eq4a} defines a morphism
$\mathcal R_i\to\mathcal G$, which lifts uniquely to $\G$ by \eqref{eq2a}.

By Lemma~\ref{rem:connected-family}, all these reflections have the
class $c_i=[r_{w_i}]$.
Since $r_{w_i}$ is an involution defined over $A$,
$c_i^2=1$ and $\operatorname{Frob}_\kappa(c_i)=c_i$.
For $g\in\OO(L\otimes_A A',h)$, preservation of
$B_i\otimes_A A'$ and $h$ gives $gw_i\in\mathcal R_i(A')$ and
$[g]c_i[g]^{-1}=[r_{gw_i}]=c_i$.
Since these classes $[g]$ exhaust $\Pi$, we have $c_i\in Z(\Pi)$.
\end{proof}

\begin{theorem}
The\label{thm4a} classes $c_i$, $i\in\mathcal I$, generate $\Pi$.
In particular, $\pi_0(\Gt)$ is a constant elementary abelian $2$-group over $\kappa$.
\end{theorem}

\begin{proof}
By Corollary~\ref{prop3a} and Proposition~\ref{prop4a}, $\Pi$ is generated
by the $c_i$ and is an elementary abelian $2$-group with trivial Galois action.
Since $\pi_0(\Gt)$ is finite \'etale, it is constant
\cite[2.16 and~2.18]{Milne}.
\end{proof}

\section{The canonical morphism and its kernel}\label{sec5}

\subsection{Smoothness and surjectivity}

We use the action of integral reflections on the canonical quotients
to prove that $\varphi$ is smooth and surjective.
For an extension field $K/\kappa$ and
$\bar v\in\vb_i\otimes_\kappa K$ with
$\overline Q_i(\bar v)\ne0$, define the isometry
\begin{equation}\label{eq5a}
r_{\bar v}(\bar x)=\bar x-\frac{\overline\Lambda_i(\bar x,\bar v)}{\overline Q_i(\bar v)}\bar v
\qquad(\bar x\in\vb_i\otimes_\kappa K).
\end{equation}
It is the identity precisely when $\overline\Lambda_i(-,\bar v)=0$,
which can occur only in odd dimension;
otherwise it is a symmetry, with $\rank_K(I-r_{\bar v})=1$.
In even dimension $\overline\Lambda_i$ is nondegenerate, and
\eqref{eq5a} is the reflection formula of
\cite[pp.~144--145, Theorem~11.11]{Taylor}.

Each $H_i$ is smooth of dimension $\binom{\dim\vb_i}{2}$,
and $H_i^\circ$ is reductive. The group $H_i$ is connected in odd
dimension; in positive even dimension, the Dickson invariant identifies
$\pi_0(H_i)$ with $(\Z/2\Z)_\kappa$
\cite[Theorem~C.2.11, Remark~C.2.12, Proposition~C.3.10, and Example~C.6.1]{Conrad}.

\begin{samepage}
\begin{lemma}
Let\label{lem5a} $i\in\mathcal I$ and let $A'/A$ be finite unramified with
residue field $\kappa'$. For $v\in\mathcal R_i(A')$, let $\bar v$ be its
image in $\vb_i\otimes_\kappa\kappa'$ and let
$\overline{r_v}\in\Gt(\kappa')$ be the reduction of $r_v$ via \eqref{eq2c}.
Then $\varphi_i(\overline{r_v})=r_{\bar v}$ and
$\varphi_j(\overline{r_v})=I$ for every $j\ge0$ with $j\ne i$.
\end{lemma}
\end{samepage}

\begin{proof}
Write $A_j',B_j',Z_j'$ for the scalar extensions to $A'$.
Reducing \eqref{eq4a} on $B_i'/Z_i'$ gives
$\varphi_i(\overline{r_v})=r_{\bar v}$ by \eqref{eq2d}--\eqref{eq2f}.

For $j\ne i$ and $x\in B_j'$, put $c_x=2h(x,v)/h(v)$,
so that $r_v(x)-x=-c_xv$.
Since $v\in A_i'$ and $x\in A_j'$, one has
$h(x,v)\in\pi^{\max\{i,j\}}A'$ and
$v_\pi(c_x)\ge\max\{0,j-i\}$.
Consequently $c_xv\in A_j'$ and
\[
h(c_xv)\in2\pi^{j+|i-j|}A',\qquad
h(c_xv,B_j')\subset\pi^{j+|i-j|}A'.
\]
Since $|i-j|\ge1$, equation~\eqref{eq2b} gives $c_xv\in Z_j'$,
so $\varphi_j(\overline{r_v})=I$.
\end{proof}

\begin{proposition}\label{prop5a}
The morphism $\varphi:\Gt\to H$ is smooth and surjective, with kernel $U$.
\end{proposition}

\begin{proof}
Smoothness and surjectivity may be checked over $\kb$.
Fix $i\in\mathcal I$ and let
$\gamma_i:(\mathcal R_i)_{\kb}\to\Gt_{\kb}$ be the reduction
of the reflection morphism of Proposition~\ref{prop4a}.
For $\bar v,\bar w\in\vb_i\otimes_\kappa\kb$ with
$\overline Q_i(\bar v)\ne0$, choose lifts
$\tilde v,\tilde w\in(B_i/\pi B_i)\otimes_\kappa\kb$.
By Lemma~\ref{lem5a},
$\varphi_{\kb}(\gamma_i(\tilde v))
=(I,\ldots,r_{\bar v},\ldots,I)$,
with $r_{\bar v}$ in the $i$th factor.
Since $(\mathcal R_i)_{\kb}$ is reduced, this formula determines
the morphism $\varphi_{\kb}\circ\gamma_i$.
The morphism
\[
(\mathcal R_i)_{\kb}\longrightarrow\Gt_{\kb},\qquad
\tilde v'\longmapsto\gamma_i(\tilde v)^{-1}\gamma_i(\tilde v')
\]
sends the $\kb[\varepsilon]/(\varepsilon^2)$-point
$\tilde v+\varepsilon\tilde w$ to a point reducing to $I$.
By \eqref{eq5a}, the corresponding Zariski tangent vector maps under
$d\varphi_I$ to $(0,\ldots,T_{\bar v,\bar w},\ldots,0)$,
with $T_{\bar v,\bar w}$ in the $i$th factor, where
\[
 T_{\bar v,\bar w}:
 \vb_i\otimes_\kappa\kb\longrightarrow\vb_i\otimes_\kappa\kb,
 \qquad \bar x\longmapsto
 \frac{\overline\Lambda_i(\bar x,\bar v)\bar w+
       \overline\Lambda_i(\bar x,\bar w)\bar v}{\overline Q_i(\bar v)}.
\]

Put $m=\dim\vb_i$. The radical of $\overline\Lambda_i$ has
dimension at most one, and $\overline Q_i$ is nonzero on
every nonzero vector in it.
Since $\kb$ is infinite, choose a basis
$\bar v_1,\ldots,\bar v_m$ of $\vb_i\otimes_\kappa\kb$
with $\overline Q_i(\bar v_a)\ne0$, taking $\bar v_m$
to span the radical when it is nonzero.
Put $T_{ab}=T_{\bar v_a,\bar v_b}$ for $1\le a<b\le m$.
For each $1\le a<m$, choose
$\bar x_a\in\vb_i\otimes_\kappa\kb$ satisfying
$\overline\Lambda_i(\bar x_a,\bar v_a)=1$ and
$\overline\Lambda_i(\bar x_a,\bar v_b)=0$ for $b\ne a$.
Such vectors exist because $\overline\Lambda_i$ is nondegenerate
on the whole space when its radical is zero, and on the span of
$\bar v_1,\ldots,\bar v_{m-1}$ otherwise.
Suppose $\sum_{a<b}c_{ab}T_{ab}=0$, with $c_{ab}\in\kb$.
For $a<b$, evaluation at $\bar x_a$ and comparison of the
$\bar v_b$-coefficient give
$c_{ab}/\overline Q_i(\bar v_a)=0$, hence $c_{ab}=0$.
Thus the $T_{ab}$ are linearly independent.
Since each $T_{ab}$ belongs to
$\operatorname{Lie}((H_i)_{\kb})$ and this Lie algebra has
dimension $\binom m2$, the $T_{ab}$ form a basis.
The image of $d\varphi_I$ therefore contains
$\operatorname{Lie}((H_i)_{\kb})$ as the $i$th direct summand of
$\operatorname{Lie}(H_{\kb})$.
Applying this for every $i\in\mathcal I$ proves that
$d\varphi_I$ is surjective.

The homomorphism $\varphi_{\kb}$ between smooth groups is therefore
smooth, with open image containing $H_{\kb}^\circ$
\cite[A.69 and~A.71]{Milne}.
For each $i\in\mathcal I_{\mathrm{ev}}$, Lemma~\ref{lem5a}
gives an element in this image whose $i$th component is a symmetry
and whose other components are $I$.
These elements represent generators of $\pi_0(H_{\kb})$, since a
symmetry in even dimension has nontrivial Dickson invariant
\cite[proof of Proposition~C.2.8]{Conrad}.
Thus $\varphi_{\kb}$ is surjective.
The smooth kernel of $\varphi$ is reduced and hence equals $U$
by \eqref{eq1b}.
\end{proof}

\subsection{Unipotence of the kernel}

\begin{proposition}
The\label{prop5b} kernel $U$ is unipotent.
\end{proposition}

\begin{proof}
Suppose that $\bar g\in U(\kb)$ has odd prime order $l$.
Choose a finite extension $\kappa'/\kappa$ over which $\bar g$ and a
primitive $l$th root of unity $\bar\zeta$ are defined, and let $A'/A$
be the corresponding unramified extension.
By Hensel's lemma, $\bar\zeta$ lifts to a primitive $l$th root
of unity $\zeta\in A'$.
Write $\mu_{l,A'}$ for the group scheme of $l$th roots of unity
over $A'$, with special fiber $\mu_{l,\kappa'}$.
The homomorphism $\mu_{l,\kappa'}\to\Gt_{\kappa'}$ sending
$\bar\zeta$ to $\bar g$ lifts to $\mu_{l,A'}\to\G_{A'}$ by
\cite[Corollary~B.3.5]{Conrad}, since $A'$ is complete,
$\G_{A'}$ is smooth affine, and $\mu_{l,A'}$ is of multiplicative type.
Evaluating the lifted homomorphism at $\zeta$ gives
$g\in\G(A')$ of order $l$ with reduction $\bar g$.
Under \eqref{eq2c}, $g$ is an integral isometry of $L'=L\otimes_A A'$.

The weight decomposition of the $\mu_{l,A'}$-module $L'$ gives
$L'=\bigoplus_{a\in\Z/l\Z}E_a$, where
$E_a=\ker(g-\zeta^aI:L'\to L')$
\cite[Remark~B.2.4]{Conrad}.
Invariance of $h$ gives $h(E_a,E_b)=0$ unless $a+b=0$.
Since $g\ne I$, choose $a\ne0$ with $E_a\ne0$.
Nondegeneracy of $h$ over the fraction field gives
$h(E_a,E_{-a})=\pi^mA'$ for some $m\ge0$.
Choose $v\in E_a$ and $w\in E_{-a}$ with $h(v,w)=\pi^m$.
Orthogonality then gives $h(v,L')=h(w,L')=\pi^mA'$.
Since $2a\ne0$ in $\Z/l\Z$, both $E_a$ and $E_{-a}$ are
totally isotropic.
By \eqref{eq1a}, $v,w\in B_m\otimes_A A'$, and their images
$\bar v,\bar w\in\vb_m\otimes_\kappa\kappa'$ satisfy
$\overline\Lambda_m(\bar v,\bar w)=1$.
In particular $\bar v\ne0$. Since $g$ induces $\varphi_m(\bar g)$
on $\vb_m\otimes_\kappa\kappa'$, the equality $gv=\zeta^av$ gives
$\varphi_m(\bar g)\bar v=\bar\zeta^{\,a}\bar v\ne\bar v$,
as $a\ne0$ and $\bar\zeta$ has order $l$.
This contradicts $\bar g\in U(\kappa')$.

Every $\bar g\in U(\kb)$ belongs to the finite group $U(\kappa')$ for some
finite extension $\kappa'/\kappa$. Hence $\bar g$ has $2$-power order
and is unipotent in characteristic $2$ \cite[2.4.1]{Springer}.
Since $U$ is smooth by Proposition~\ref{prop5a},
\cite[Corollary~14.12]{Milne} implies that $U$ is unipotent.
\end{proof}

\subsection{Components and rational points}\label{subsec:structure-theorem}

\begin{proposition}\label{prop5c}
There is an exact sequence of finite \'etale $\kappa$-group schemes
\begin{equation}\label{eq5b}
1\longrightarrow\pi_0(U)\longrightarrow\pi_0(\Gt)
\longrightarrow\pi_0(H)\longrightarrow1.
\end{equation}
For every finite extension $\kappa'/\kappa$, $\varphi$ induces a surjection
\begin{equation}\label{eq5c}
\Gt^\circ(\kappa')\longrightarrow H^\circ(\kappa').
\end{equation}
\end{proposition}

\begin{proof}
We first prove $U\cap\Gt^\circ=U^\circ$.
Surjectivity of $\varphi$ gives $\varphi(\Gt^\circ)=H^\circ$.
By Propositions~\ref{prop5a} and~\ref{prop5b}, $U^\circ$ lies
in the unipotent radical $R_u(\Gt^\circ)$.
Conversely, $\varphi(R_u(\Gt^\circ))$ is a smooth connected
normal unipotent subgroup of the reductive group $H^\circ$,
hence trivial.
Since $R_u(\Gt^\circ)$ is connected, it lies in $U^\circ$.
Thus $U^\circ=R_u(\Gt^\circ)$, and
$Q=\Gt^\circ/U^\circ$ is reductive
\cite[Proposition~19.11(b)]{Milne}.
Let $f:Q\to H^\circ$ be the induced surjection.
The kernel $(U\cap\Gt^\circ)/U^\circ$ of $f$ is finite \'etale,
since $U\cap\Gt^\circ$ is open in $U$ with identity component $U^\circ$.

As a finite \'etale normal subgroup of the connected group $Q$,
$\ker f$ is central \cite[Remark~12.39(a)]{Milne}.
It is also unipotent, being a quotient of a subgroup of $U$.
Since $Z(Q)$ is of multiplicative type, the inclusion
$\ker f\hookrightarrow Z(Q)$ is trivial
\cite[Corollaries~17.62(a) and~14.18(a)]{Milne}.
Thus $\ker f=1$, giving
\begin{equation}\label{eq5d}
U\cap\Gt^\circ=U^\circ.
\end{equation}
Since $\varphi(\Gt^\circ)=H^\circ$, every component of $\Gt_{\kb}$
mapping into $H_{\kb}^\circ$ contains a point of $U(\kb)$.
Together with \eqref{eq5d} and the surjectivity of $\varphi$,
this gives \eqref{eq5b}.

For a finite extension $\kappa'/\kappa$, each fiber of
$\Gt^\circ\to H^\circ$ over a $\kappa'$-point is a
$U^\circ_{\kappa'}$-torsor by \eqref{eq5d}.
Lang's theorem \cite[Corollary~17.98]{Milne} gives a
$\kappa'$-point in each fiber, proving \eqref{eq5c}.
\end{proof}

\begin{theorem}\label{thm1a}
The classes $c_i$ with $i\in\mathcal I_{\mathrm{ev}}$ split \eqref{eq5b}:
\begin{equation}\label{eq5e}
\pi_0(\Gt)\simeq\pi_0(U)\times(\Z/2\Z)^{\#\mathcal I_{\mathrm{ev}}}_\kappa.
\end{equation}
Here $\pi_0(U)$ is generated by the $c_i$ with
$i\in\mathcal I_{\mathrm{odd}}$ and is isomorphic to
$(\Z/2\Z)^\beta_\kappa$ for some $\beta\ge0$.
$U\simeq\A^{d-\dim H}_\kappa\times\pi_0(U)$ as $\kappa$-varieties,
and $\varphi$ is surjective on $\kappa'$-points for all finite $\kappa'/\kappa$.
\end{theorem}

\begin{proof}
Let $p:\pi_0(\Gt)\to\pi_0(H)$ be the map in \eqref{eq5b}.
Identify $\pi_0(H)$ with
$(\Z/2\Z)^{\#\mathcal I_{\mathrm{ev}}}_\kappa$ by the Dickson
invariants, and write $\mathbf e_i\in\pi_0(H)(\kappa)$ for the
standard generators. Lemma~\ref{lem5a} gives
$p(c_i)=\mathbf e_i$ for $i\in\mathcal I_{\mathrm{ev}}$ and $p(c_i)=0$
for $i\in\mathcal I_{\mathrm{odd}}$.
By Theorem~\ref{thm4a}, $\mathbf e_i\mapsto c_i$ defines a
section of $p$, and $\pi_0(U)=\ker p$ is a constant elementary
abelian $2$-group generated by the $c_i$ with
$i\in\mathcal I_{\mathrm{odd}}$.

The group $U^\circ$ is smooth, connected, and unipotent of dimension
$d-\dim H$. Since $\kappa$ is perfect,
$U^\circ\simeq\A^{d-\dim H}_\kappa$ as $\kappa$-varieties
\cite[14.63 and~14.66]{Milne}.
Since $\pi_0(U)$ is constant, each component of $U$ is a
$U^\circ$-torsor over $\kappa$.
These torsors are trivial by Lang's theorem
\cite[Corollary~17.98]{Milne}, giving the asserted isomorphism
of $\kappa$-varieties.

Fix a finite extension $\kappa'/\kappa$ and $g_H\in H(\kappa')$.
Choose $w_i\in\mathcal R_i(A)$ for $i\in\mathcal I_{\mathrm{ev}}$
and a product $\bar r$ of the reductions
$\overline{r_{w_i}}\in\Gt(\kappa)\subset\Gt(\kappa')$ such that
$\varphi(\bar r)^{-1}g_H\in H^\circ(\kappa')$.
Proposition~\ref{prop5c} gives $\bar g_0\in\Gt^\circ(\kappa')$ with
$\varphi(\bar g_0)=\varphi(\bar r)^{-1}g_H$.
Then $\varphi(\bar r\bar g_0)=g_H$.
\end{proof}

By Theorem~\ref{thm1a},
$\#\Gt(\kappa)=2^\beta q^{d-\dim H}\#H(\kappa)$.
Substitution in \eqref{eq:smooth-model-density} gives
\begin{equation}\label{eq:density-reduction}
\beta_L=2^{\beta-1}q^N
 \prod_{i\in\mathcal I}
 \bigl(q^{-\dim H_i}\#\OO(\vb_i,\overline Q_i)_{\red}(\kappa)\bigr).
\end{equation}

\part{Local densities in lattice invariants}\label{part:local-densities}

\section{The volume exponent}\label{sec:volume-exponent}

The integral factorization and the construction of smooth families
also identify the integral Lie lattice of $\G$ in terms of the $B_i$
(Proposition~\ref{prop:integral-lie-lattice}).
Corollary~\ref{cor:N-volume-comparison}
reduces $N$ in \eqref{eq:smooth-model-density} to a lattice determinant,
evaluated in Theorem~\ref{thm:volume-exponent}.
We first recall the lattice invariants used for $N$ and $\beta$
\cite[Sections~63A, 93A, and~93E]{OMeara}.

\subsection{O'Meara's lattice invariants}\label{subsec:omeara-data}
\label{subsec:norm-weight-data}\label{subsec:fundamental-invariants}

Fix a Jordan splitting $L=\perp_{i\ge0}L_i$, with ranks $n_i$ and
occurring scales $\mathcal S$ as in Section~\ref{subsec:notation}.
For a nonzero lattice $M$, its \emph{norm group}
$\mathfrak gM=h(M)+2\mathfrak sM$ is the smallest additive subgroup
of $F$ containing $h(M)=\{h(x):x\in M\}$.
An element $a\in\mathfrak gM$ with $aA=\mathfrak nM$ is a
\emph{norm generator} \cite[Section~93A, pp.~251--254]{OMeara}.
For any such $a$, the \emph{weight} $\mathfrak wM$ is the smallest
fractional ideal containing $2\mathfrak sM$ such that
\begin{equation}\label{eq:norm-group-decomposition}
\mathfrak gM=aA^2+\mathfrak wM,
\end{equation}
where $A^2=\{x^2:x\in A\}$ \cite[Proposition~93:4, p.~254]{OMeara}.
The lattice $M$ has \emph{norm exponent} $v_\pi(\mathfrak nM)$ and
\emph{weight exponent} $v_\pi(\mathfrak wM)$, where $v_\pi(\pi^rA)=r$.
The weight satisfies $2\mathfrak sM\subset\mathfrak wM\subset\mathfrak nM$.
If $\mathfrak wM\ne2\mathfrak sM$, the norm and weight exponents have
opposite parity \cite[Section~93A, p.~253]{OMeara}.

For $x\in F^\times$, define its \emph{quadratic defect ideal} and
normalized defect exponent by
\begin{equation}\label{eq:quadratic-defect}
\mathfrak d(x)=\bigcap_{z\in F}(x-z^2)A,\qquad
d(x)=v_\pi(\mathfrak d(x))-v_\pi(x),
\end{equation}
where $v_\pi(0)=+\infty$ \cite[Section~63A, pp.~159--161]{OMeara}.
Equivalently, $d(x)=\sup_{z\in F}\{v_\pi(x-z^2)-v_\pi(x)\}$;
in particular, $d(x)=+\infty$ if $x\in F^{\times2}$.
For $y\in F^\times$, we have $\mathfrak d(xy^2)=y^2\mathfrak d(x)$
and $d(xy^2)=d(x)$.

For every $i\ge0$, put
\begin{equation}\label{eq:canonical-norm-weight-exponents}
\nu_i=v_\pi(\mathfrak nA_i),\qquad
\omega_i=v_\pi(\mathfrak wA_i),\qquad\text{so that }\nu_i\le\omega_i.
\end{equation}
These exponents depend only on $L$.
Equation~\eqref{eq:canonical-lattice-jordan} gives
\begin{equation}\label{eq:canonical-scale}
\mathfrak sA_i=\pi^iA\qquad(i\in\mathcal S).
\end{equation}
The norm group and weight of $A_i$ are the fundamental data at
scale $i$ \cite[Sections~91C and~93E]{OMeara}.
For each $i\in\mathcal S$, choose a norm generator $a_i$ of $A_i$,
so $v_\pi(a_i)=\nu_i$.
For consecutive elements $r<s$ of $\mathcal S$, define the
fractional ideal $\mathfrak f_r$ by
\begin{equation}\label{eq:jordan-fundamental-ideal}
\pi^{2r}\mathfrak f_r=
\begin{cases}
a_ra_sA,&\nu_r+\nu_s\text{ odd},\\[2pt]
\mathfrak d(a_ra_s)+a_r\mathfrak wA_s+a_s\mathfrak wA_r
+2\pi^{(\nu_r+\nu_s)/2+r}A,
&\nu_r+\nu_s\text{ even}.
\end{cases}
\end{equation}
By \cite[Example~93:26, p.~267]{OMeara}, these are the ideals
introduced in \cite[Section~93E, p.~264]{OMeara}; in particular,
they depend only on $L$. Write $f_r=v_\pi(\mathfrak f_r)$.

\subsection{Canonical norm congruences}\label{subsec:N-norm-congruences}

Write $x_+=\max\{x,0\}$. An $A$-algebra is \emph{essentially smooth}
if it is a localization of a smooth $A$-algebra.
Since $h(A_i,A_i)\subset\pi^iA$, we have
\begin{equation}\label{eq:norm-basis-congruence}
h\left(\sum_{a=1}^n x_av_a\right)
\equiv\sum_{a=1}^n x_a^2h(v_a)\pmod{2\pi^iA}
\qquad(v_a\in A_i,\ x_a\in A).
\end{equation}

\begin{lemma}\label{lem:norm-linearization}
For every $i\ge0$, there is an $A$-basis $v_1,\ldots,v_n$ of $A_i$
with nondecreasing norm valuations and the following properties.
If $\nu_i\ge e+i$, all basis norms have valuation at least $e+i$.
If $\nu_i<e+i\le\omega_i$, only $v_1$ has norm valuation below $e+i$,
namely $\nu_i$.
If $\omega_i<e+i$, precisely $v_1,v_2$ have norm valuations below $e+i$,
namely $\nu_i,\omega_i$, which have opposite parity.
In this basis,
\begin{equation}\label{eq:norm-lattice-basis}
B_i=\pi^{\lceil(e+i-\nu_i)_+/2\rceil}Av_1
\oplus\pi^{\lceil(e+i-\omega_i)_+/2\rceil}Av_2
\oplus\bigoplus_{a=3}^n Av_a.
\end{equation}
The summand containing $v_2$ is omitted when $n=1$.
For an essentially smooth $A$-algebra $R$, the pairing and norm
conditions in \eqref{eq1a}, interpreted over $R$, describe $B_i\otimes_A R$.
\end{lemma}
\begin{proof}
Start with any $A$-basis $v_1,\ldots,v_n$ of $A_i$.
Suppose that distinct basis vectors $v_a,v_b$ have norm valuations
$v_\pi(h(v_a))\le v_\pi(h(v_b))<e+i$ of the same parity.
Since squaring is bijective on $\kappa$, there is $\mu\in A$ such that
$v_\pi(h(v_b)+\mu^2h(v_a))>v_\pi(h(v_b))$.
By \eqref{eq:norm-basis-congruence}, replacing $v_b$ by $v_b-\mu v_a$
strictly increases the bounded integer
$\sum_{c=1}^n\min\{v_\pi(h(v_c)),e+i\}$.
Thus the process terminates with at most two basis vectors $v_a$
satisfying $v_\pi(h(v_a))<e+i$; if there are two,
their norm valuations have opposite parity.
Order the basis by nondecreasing norm valuation.
By \eqref{eq:norm-basis-congruence}, if no such basis vector remains
then $\nu_i\ge e+i$; otherwise $v_\pi(h(v_1))=\nu_i$.
If only $v_1$ has norm valuation below $e+i$, the same congruence gives
$v_\pi(h(x))=\nu_i+2v_\pi(x_1)$ for
$x=\sum_a x_av_a\in A_i$ with $v_\pi(h(x))<e+i$.
Thus no represented norm has valuation below $e+i$ of parity opposite
to $\nu_i$.
Since $2\mathfrak sA_i\subset2\pi^iA$,
\cite[Example~93:5, p.~254]{OMeara} gives $\omega_i\ge e+i$ in this case;
if two such basis vectors remain, $v_\pi(h(v_2))=\omega_i$.

Let $R$ be essentially smooth over $A$, including $R=A$.
Then $\pi$ is a nonzerodivisor in $R$ and $R/\pi R$ is reduced.
For $u,v\in A^\times$, $x,y\in R$, and $k\ge0$, reduction modulo $\pi$
and induction on $k$ give
\[
ux^2+\pi vy^2\in\pi^kR
\quad\Longleftrightarrow\quad
x\in\pi^{\lceil k/2\rceil}R,\qquad y\in\pi^{\lfloor k/2\rfloor}R.
\]
Apply this criterion, or its one-term version, to the coefficients
$h(v_a)$ with $v_\pi(h(v_a))<e+i$ in
\eqref{eq:norm-basis-congruence}, after factoring out powers of $\pi$. The norm condition over $R$ gives exactly the $R$-span
of the vectors in \eqref{eq:norm-lattice-basis}.
The pairing conditions defining $A_i$ commute with flat base change.
\end{proof}

For $i\ge0$, Lemma~\ref{lem:norm-linearization} gives
\begin{equation}\label{eq:norm-congruence-index}
\lambda_i:=\operatorname{length}_A(A_i/B_i)
=\left\lceil\frac{(e+i-\nu_i)_+}{2}\right\rceil
+\left\lceil\frac{(e+i-\omega_i)_+}{2}\right\rceil.
\end{equation}
The map $v\mapsto h(v)\bmod2\pi^iA$ induces an isomorphism of additive
groups from $A_i/B_i$ onto the image of
$\mathfrak gA_i=h(A_i)+2\mathfrak sA_i$ in $A/2\pi^iA$,
since $2\mathfrak sA_i\subset2\pi^iA$.
This image has order $q^{\lambda_i}$.
For $i\in\mathcal S$, the bounds $\nu_i\le\omega_i\le e+i$ and
the weight parity rule after \eqref{eq:norm-group-decomposition} give
\begin{equation}\label{eq:N-norm-index-at-scale}
\lambda_i=e+i-\left\lfloor\frac{\nu_i+\omega_i}{2}\right\rfloor.
\end{equation}

\subsection{The integral Lie lattice}
\label{subsec:integral-lie-lattice}

The orthogonal Lie algebra is
\[
\mathfrak{so}(V,h)=\{X\in\End_F(V):
h(Xv,w)+h(v,Xw)=0\text{ for all }v,w\in V\}.
\]
In the fixed basis of $L$, use
$L\otimes_A L\xrightarrow{\sim}\Mat_n(A)$,
$v\otimes w\mapsto vw^t$, and its scalar extensions.
Let $\mathcal A_{\mathrm{alt}}\subset\Mat_n(A)$ be the lattice of
skew-symmetric matrices with zero diagonal.
The first isomorphism below is induced by an alternating $A$-bilinear
map on $L\times L$; composing $\jmath_F=\jmath_A\otimes_A F$
with right multiplication by $\delta$ in $\Mat_n(F)$ gives the second:
\begin{equation}\label{eq:exterior-lie-map}
\jmath_A:\extwedge_A^2L\xrightarrow{\sim}\mathcal A_{\mathrm{alt}},
\quad \jmath_A(v\wedge w)=vw^t-wv^t,
\qquad \rho:\extwedge_F^2V\xrightarrow{\sim}\mathfrak{so}(V,h),
\quad \rho(z)=\jmath_F(z)\delta.
\end{equation}
For an $A$-algebra $R$, write
$\jmath_R=\jmath_A\otimes_A R:
\extwedge_R^2(L\otimes_A R)\xrightarrow{\sim}\mathcal A_{\mathrm{alt}}\otimes_A R$.
For a flat $A$-algebra $R$, we also use $\rho$ for its scalar extension
to $R[1/\pi]$.
Since $B_i=A_i$ and $B_{i+1}=\pi B_i$ for $i\ge s_t+e$ by
\eqref{eq:canonical-lattice-jordan},
\begin{equation}\label{eq:integral-exterior-lattice}
\mathcal J_L:=\sum_{i\ge0}\pi^{-i}\extwedge_A^2B_i
=\sum_{i=0}^{s_t+e}\pi^{-i}\extwedge_A^2B_i
\end{equation}
is a full $A$-lattice in $\extwedge_F^2V$.
The relative tangent module $\operatorname{Lie}(\G)$ is identified with
$\ker\bigl(\G(A[\varepsilon]/(\varepsilon^2))\to\G(A)\bigr)$.
The differential at the identity of the composite
$\G\to\mathcal G\hookrightarrow\GL(L)$ is injective over $A$,
since it is injective over $F$ and $\operatorname{Lie}(\G)$ is $A$-free.
We thus regard $\operatorname{Lie}(\G)$ as a full $A$-lattice in
$\mathfrak{so}(V,h)$.

\begin{proposition}\label{prop:integral-lie-lattice}
As $A$-lattices in $\mathfrak{so}(V,h)$, we have
$\operatorname{Lie}(\G)=\rho(\mathcal J_L)$.
\end{proposition}

\begin{proof}
We first prove $\rho(\mathcal J_L)\subset\operatorname{Lie}(\G)$.
Fix $i\ge0$ and $v,w\in B_i$, and put
$Z=(v\ w)$ and $Y=\pi^{-i}Z^t\delta$.
As in the proof of Lemma~\ref{lem3d}, set
\[
C(t)=\begin{pmatrix}0&1\\-1&0\end{pmatrix}
+t\cdot\begin{pmatrix}
h(v)/(2\pi^i)&0\\
h(v,w)/\pi^i&h(w)/(2\pi^i)
\end{pmatrix}.
\]
The definition of $B_i$ gives $Y\in\Mat_{2\times n}(A)$ and
$C(t)\in\Mat_2(A[t])$, with $C(t)+C(t)^t=tYZ$.
Thus $X=\Spec A[t,\det C(t)^{-1}]$ is smooth affine over $A$,
and $0\in X(A)$ since $\det C(0)=1$.
Since $Z^t\delta=\pi^iY$, the identity
\eqref{eq:wall-matrix-identity}, applied over $A[t,\det C(t)^{-1}]$
with $C=C(t)$, shows that $u_t=I-tZC(t)^{-1}Y$ defines a morphism
$\gamma:X\to\mathcal G$, with $u_0=I$ and
$u_t^{-1}=I-tZC(t)^{-t}Y$.
Since $X$ is smooth over $A$, the universal property \eqref{eq2a}
gives a unique lift $\widehat\gamma:X\to\G$, with
$\widehat\gamma(0)=I$.
Evaluating at $t=\varepsilon$ gives a point
$\widehat\gamma(\varepsilon)\in\G(A[\varepsilon]/(\varepsilon^2))$
with image $I-\varepsilon ZC(0)^{-1}Y\in\GL(L)(A[\varepsilon]/(\varepsilon^2))$.
The corresponding element of $\operatorname{Lie}(\G)$ has image
$-ZC(0)^{-1}Y=\pi^{-i}\rho(v\wedge w)$ in $\End_A(L)$.
Varying $i,v,w$ and taking the $A$-span gives
$\rho(\mathcal J_L)\subset\operatorname{Lie}(\G)$.

For the reverse inclusion, write $\G=\Spec C_{\G}$ and let
$\mathfrak p_\xi\subset C_{\G}$ correspond to the generic point $\xi$ of an
irreducible component of $\Gt$.
By smoothness, $R=(C_{\G})_{\mathfrak p_\xi}$ is an essentially smooth
discrete valuation ring with uniformizer $\pi$, faithfully flat over $A$.
Let $g_{\G}:\Spec R\to\G$ be the localization morphism, and let
$g\in\GL(L)(R)$ be its matrix image.

Choose an $A$-basis $(X_\alpha)_{\alpha=1}^d$ of $\operatorname{Lie}(\G)$.
For each $\alpha$, represent $X_\alpha$ by a point
$\tau_\alpha\in\G(A[\varepsilon]/(\varepsilon^2))$.
In $\G(R[\varepsilon]/(\varepsilon^2))$, form the product of the constant extension of
$g_{\G}$ and the scalar extension of $\tau_\alpha$.
Its image under the group homomorphism $\G\to\GL(L)$ is
$g(I+\varepsilon X_\alpha)\in\GL(L)(R[\varepsilon]/(\varepsilon^2))$.
The corresponding $A$-algebra map
$\psi_\alpha:C_{\G}\to R[\varepsilon]/(\varepsilon^2)$ reduces to
$f\mapsto f/1$ modulo $\varepsilon$.
It therefore sends $C_{\G}\setminus\mathfrak p_\xi$ to units and extends
uniquely to $\widetilde{\psi}_\alpha:R\to R[\varepsilon]/(\varepsilon^2)$,
$f/s\mapsto\psi_\alpha(f)\psi_\alpha(s)^{-1}$.
Since $\widetilde{\psi}_\alpha\bmod\varepsilon=\mathrm{id}_R$, writing
$\widetilde{\psi}_\alpha(r)=r+\varepsilon D_\alpha(r)$ for $r\in R$
defines an $A$-derivation $D_\alpha:R\to R$.

Let $c_{ab}\in C_{\G}$ be the pullbacks of the matrix coordinates along
$\G\to\mathcal G\hookrightarrow\GL(L)$, so $g_{ab}=c_{ab}/1$.
The $(a,b)$-entry of $g(I+\varepsilon X_\alpha)$ is $\psi_\alpha(c_{ab})$;
the extension property gives
$\psi_\alpha(c_{ab})=\widetilde{\psi}_\alpha(g_{ab})=g_{ab}+\varepsilon D_\alpha(g_{ab})$.
For matrices over $R$, write $D_\alpha((r_{ab}))=(D_\alpha(r_{ab}))$.
Thus $g+\varepsilon D_\alpha(g)=g(I+\varepsilon X_\alpha)$ in $\GL(L)(R[\varepsilon]/(\varepsilon^2))$.
Comparing $\varepsilon$-coefficients gives $D_\alpha(g)=gX_\alpha$.
Multiplying on the left by $g^{-1}$ in $\Mat_n(R)$ yields
$g^{-1}D_\alpha(g)=X_\alpha$.
By faithful flatness, it suffices to prove
\[
 g^{-1}D_\alpha(g)\in\rho(\mathcal J_L)\otimes_A R
 \qquad(1\le\alpha\le d).
\]

Fix $\alpha$. The proofs of Lemmas~\ref{lem3c} and~\ref{lem3b}
apply over any discrete valuation ring with fraction field of
characteristic different from $2$. Thus Proposition~\ref{prop:integral-factorization}
gives $g=u_1\cdots u_m$ over $R$.
At the $k$th step ($1\le k\le m$), put $g'=(u_1\cdots u_{k-1})^{-1}g$ and let
$\pi^sR$, $s\ge0$, be the ideal generated by the values of $\chi_{g'}$
on $(I-g')(L\otimes_A R)$.
Lemma~\ref{lem3c}, applied over $R$, gives
$v_1,\ldots,v_j\in(I-g')(L\otimes_A R)$, with $j\in\{1,2\}$, such that
$E=\pi^{-s}(\chi_{g'}(v_a,v_b))_{a,b}\in\GL_j(R)$.
Equations~\eqref{eq3b}--\eqref{eq3c} give
$h(v_a,L\otimes_A R)\subset\pi^sR$ and
$h(v_a)=2\chi_{g'}(v_a,v_a)\in2\pi^sR$.
Thus $v_a\in B_s\otimes_A R$ by the scalar-extension assertion of
Lemma~\ref{lem:norm-linearization}.
By \eqref{eq3f}, the corresponding factor is
$u_k=I-\pi^{-s}ZE^{-1}Z^t\delta$, where $Z=(v_1\ \cdots\ v_j)$.
Every $R$-linear isometry of $L\otimes_A R$ preserves the conditions
in \eqref{eq1a}, hence all $B_i\otimes_A R$ by
Lemma~\ref{lem:norm-linearization}.

Fix $k$ and write $u=u_k$.
Choose an $A$-basis $e_1,\ldots,e_n$ of $B_s$ and write
$v_a=\sum_{p=1}^n\zeta_{pa}e_p$, with $\zeta_{pa}\in R$.
Since $D_\alpha|_A=0$ and the coordinates of each $e_p$ in the fixed
basis of $L$ lie in $A$,
$D_\alpha(v_a)=\sum_{p=1}^nD_\alpha(\zeta_{pa})e_p\in B_s\otimes_A R$.
Apply $D_\alpha$ to \eqref{eq3f} in the form $\pi^s(I-u)=ZE^{-1}Z^t\delta$.
Since $D_\alpha(\pi)=0$ and $D_\alpha(\delta)=0$, the product rule gives,
in $\Mat_n(R[1/\pi])$,
\[
 \pi^s u^{-1}D_\alpha(u)\delta^{-1}
 =-u^{-1}\bigl(D_\alpha(Z)E^{-1}Z^t
       +ZD_\alpha(E^{-1})Z^t+ZE^{-1}D_\alpha(Z)^t\bigr)
 \in (B_s\otimes_A B_s)\otimes_A R,
\]
using $D_\alpha(E^{-1})\in\Mat_j(R)$ and
$u^{-1}(B_s\otimes_A R)=B_s\otimes_A R$.
Applying $D_\alpha$ to $u^t\delta u=\delta$ shows that the displayed
matrix is skew-symmetric. Since $R$ has no $2$-torsion, it lies in
$\jmath_R((\extwedge_A^2B_s)\otimes_A R)$.
Right multiplication by $\pi^{-s}\delta$ and
\eqref{eq:exterior-lie-map}--\eqref{eq:integral-exterior-lattice} give
$u^{-1}D_\alpha(u)\in\rho(\mathcal J_L)\otimes_A R$.

For each $k$ and $i\ge0$, \eqref{eq:exterior-lie-map} gives
$u_k\rho(v\wedge w)u_k^{-1}=\rho(u_kv\wedge u_kw)$
for $v,w\in B_i\otimes_A R$.
As $u_k$ and $u_k^{-1}$ preserve all $B_i\otimes_A R$,
conjugation by $u_k$ preserves $\rho(\mathcal J_L)\otimes_A R$.
The product rule therefore gives
\[
 g^{-1}D_\alpha(g)
 =\sum_{k=1}^m
   (u_{k+1}\cdots u_m)^{-1}
   \bigl(u_k^{-1}D_\alpha(u_k)\bigr)(u_{k+1}\cdots u_m)
 \in\rho(\mathcal J_L)\otimes_A R,
\]
where the empty product is $I$.
This holds for every $\alpha$, proving the reverse inclusion.
\end{proof}

For full $A$-lattices in $\extwedge_F^2V$, we take determinants of
$A$-basis matrices relative to $\extwedge_A^2L$, modulo $A^\times$,
with the empty determinant for $n=1$ equal to $1$.

\begin{corollary}\label{cor:N-volume-comparison}
The volume exponent of \cite[Theorem~3.25]{Cho} satisfies
\begin{equation}\label{eq:N-lattice-determinant}
N=ne+v_\pi(\det\delta)-v_\pi(\det\mathcal J_L).
\end{equation}
\end{corollary}

\begin{proof}
Let $\mathcal M=\Mat_n(A)$ and let $\mathcal H\subset\mathcal M$ be
the lattice of symmetric matrices. Define $\operatorname{sym}:\mathcal M\to\mathcal H$
by $\operatorname{sym}(X)=X+X^t$.
Its kernel is $\mathcal A_{\mathrm{alt}}$, since $A$ has no $2$-torsion.
Since $\delta\in\mathcal M\cap\GL_n(F)$, left multiplication
$X\mapsto\delta X$ is an injective $A$-linear map $\mathcal M\to\mathcal M$.
The full sublattices $\widetilde T(A)\subset\mathcal M$ and
$\widetilde H(A)\subset\mathcal H$ constructed in
\cite[Sections~3.13 and~3.16, Theorems~3.20 and~3.22]{Cho}
satisfy $\operatorname{sym}(\delta\widetilde T(A))=\widetilde H(A)$ and
$\delta\widetilde T(A)\cap\mathcal A_{\mathrm{alt}}=
\delta\operatorname{Lie}(\G)$.
In particular, $\delta\operatorname{Lie}(\G)\subset\mathcal A_{\mathrm{alt}}\subset\mathcal M$.
By \cite[Theorem~3.25]{Cho},
\[
N=\operatorname{length}_A(\mathcal H/\widetilde H(A))
 -\operatorname{length}_A(\mathcal M/\widetilde T(A)).
\]
The image and kernel identities give an exact sequence of finite-length $A$-modules
\[
0\longrightarrow\mathcal A_{\mathrm{alt}}/\delta\operatorname{Lie}(\G)
\longrightarrow\mathcal M/\delta\widetilde T(A)
\xrightarrow{\overline{\operatorname{sym}}}
\operatorname{sym}(\mathcal M)/\widetilde H(A)
\longrightarrow0.
\]
The first arrow is induced by $\mathcal A_{\mathrm{alt}}\hookrightarrow\mathcal M$,
and $\overline{\operatorname{sym}}$ is induced by $\operatorname{sym}$.
Since $\operatorname{sym}(\mathcal M)$ consists of the symmetric matrices
with diagonal entries in $2A$,
$\operatorname{length}_A(\mathcal H/\operatorname{sym}(\mathcal M))=ne$.
The column decomposition of $\mathcal M$ gives
$\operatorname{length}_A(\mathcal M/\delta\mathcal M)=n\,v_\pi(\det\delta)$.
Left multiplication by $\delta$ induces the $A$-module isomorphism
$\mathcal M/\widetilde T(A)\xrightarrow{\sim}\delta\mathcal M/\delta\widetilde T(A)$,
$X+\widetilde T(A)\mapsto\delta X+\delta\widetilde T(A)$.
Taking lengths in the exact sequence and using
$\widetilde H(A)\subset\operatorname{sym}(\mathcal M)\subset\mathcal H$ and
$\delta\widetilde T(A)\subset\delta\mathcal M\subset\mathcal M$ gives
\[
N=ne+n\,v_\pi(\det\delta)
-\operatorname{length}_A
 \bigl(\mathcal A_{\mathrm{alt}}/\delta\operatorname{Lie}(\G)\bigr).
\]

In the fixed basis of $L$, the map $V\to V$, $v\mapsto\delta v$, induces
$\extwedge^2\delta:\extwedge_F^2V\to\extwedge_F^2V$,
$v\wedge w\mapsto(\delta v)\wedge(\delta w)$.
For $v,w\in V$, \eqref{eq:exterior-lie-map} and $\delta^t=\delta$ give
\[
 \delta\rho(v\wedge w)
 =\delta(vw^t-wv^t)\delta
 =\jmath_F\bigl((\extwedge^2\delta)(v\wedge w)\bigr)
 \in\mathcal A_{\mathrm{alt}}\otimes_A F.
\]
By Proposition~\ref{prop:integral-lie-lattice},
$\jmath_F\bigl((\extwedge^2\delta)(\mathcal J_L)\bigr)
=\delta\operatorname{Lie}(\G)\subset\mathcal A_{\mathrm{alt}}$.
Since $\jmath_F$ is injective and restricts to the isomorphism $\jmath_A$
in \eqref{eq:exterior-lie-map},
$(\extwedge^2\delta)(\mathcal J_L)\subset\extwedge_A^2L$.
Thus $\jmath_A$ induces an $A$-module isomorphism
\[
 \extwedge_A^2L\big/(\extwedge^2\delta)(\mathcal J_L)
 \xrightarrow{\sim}
 \mathcal A_{\mathrm{alt}}/\delta\operatorname{Lie}(\G).
\]
Triangularizing $\delta$ over an algebraic closure of $F$ gives
$\det(\extwedge^2\delta)=(\det\delta)^{n-1}$.
By the determinant convention, these quotients have length
$v_\pi(\det\mathcal J_L)+(n-1)v_\pi(\det\delta)$,
which proves \eqref{eq:N-lattice-determinant}.
For $n=1$, $\mathcal J_L=0$ and the same formula gives
$N=e+v_\pi(\det\delta)$.
\end{proof}

\subsection{The exterior-square filtration}\label{subsec:determinant-formula}

To evaluate \eqref{eq:N-lattice-determinant}, put
$\mathcal J_{\le i}=\sum_{j=0}^i\pi^{-j}\extwedge_A^2B_j$.
Since $\pi B_i\subset B_{i+1}\subset B_i$ by
Section~\ref{subsec:canonical-lattices}, $B_{i+1}/\pi B_i$ is a
$\kappa$-vector space.

\begin{lemma}\label{lem:N-exterior-filtration}
For every $i\ge0$, the map
\begin{equation}\label{eq:N-exterior-quotient}
\extwedge^2_\kappa(B_{i+1}/\pi B_i)
\longrightarrow \mathcal J_{\le i+1}/\mathcal J_{\le i},\qquad
\bar v\wedge\bar w\longmapsto\pi^{-i-1}v\wedge w\pmod{\mathcal J_{\le i}},
\end{equation}
is an isomorphism of $\kappa$-vector spaces.
Moreover, $\mathcal J_{\le i}=\mathcal J_{\le s_t}$ for every $i\ge s_t$.
\end{lemma}
\begin{proof}
The target is killed by $\pi$ and generated by the displayed images.
Changing $v$ or $w$ by an element of $\pi B_i$ changes
$\pi^{-i-1}v\wedge w$ by an element of
$\pi^{-i}\extwedge_A^2B_i\subset\mathcal J_{\le i}$.
Thus the alternating rule in \eqref{eq:N-exterior-quotient} induces a
surjective $\kappa$-linear map.

Reduction modulo $\pi L$ factors through the natural $\kappa$-linear maps
\begin{equation}\label{eq:N-reduction-factorization}
B_{i+1}/\pi B_i\longrightarrow A_{i+1}/\pi A_i
\hookrightarrow L/\pi L.
\end{equation}
The second map is injective because \eqref{eq:canonical-lattice-jordan} gives
$A_{i+1}\cap\pi L=\pi A_i$.
Thus the first map and the composite have kernel
$D_i=(B_{i+1}\cap\pi A_i)/\pi B_i
=(B_{i+1}\cap\pi L)/\pi B_i$.
The inclusions $h(\pi A_i,\pi A_i)\subset\pi^{i+2}A$ and
$h(\pi B_i)\subset2\pi^{i+2}A$ show that the norm induces a
Frobenius-semilinear map
\[
D_i\longrightarrow\kappa,\qquad
x+\pi B_i\longmapsto h(x)/(2\pi^{i+1})\bmod\pi.
\]
For $x=\pi y$ with $y\in A_i$, its value vanishes exactly when
$h(y)\in2\pi^iA$, equivalently $x\in\pi B_i$.
The map is therefore injective, and the perfectness of $\kappa$
gives $\dim_\kappa D_i\le1$.

Suppose that $0\ne\bar z$ lies in the kernel of
\eqref{eq:N-exterior-quotient}, with lift $z\in\extwedge_A^2B_{i+1}$.
Then $z\in\pi^{i+1}\mathcal J_{\le i}\subset\pi\extwedge_A^2L$,
so $\bar z$ maps to zero in $\extwedge_\kappa^2(L/\pi L)$.
If $D_i=0$, the composite in \eqref{eq:N-reduction-factorization} is
injective, as is its exterior square, contradicting $\bar z\ne0$.
Thus $\dim_\kappa D_i=1$. Extending a basis of $D_i$ to one of
$B_{i+1}/\pi B_i$ then gives $\bar z=\bar u\wedge\bar v$ with
$0\ne\bar u\in D_i$ and $\bar v\notin D_i$.

Choose lifts $u,v\in B_{i+1}$. The description of $D_i$ gives
$u\in\pi L\setminus\pi B_i$ and $v\notin\pi L$, while the kernel condition gives
$u\wedge v\in\pi^{i+1}\mathcal J_{\le i}$.
By \eqref{eq:exterior-lie-map} and $\pi^{i-j}B_j\subset B_i$ for $0\le j\le i$,
the columns of $\jmath_A(u\wedge v)$ lie in $\pi B_i$.
Since $v\notin\pi L$, choose $x\in L$ with $v^tx=1$.
As $u^tx\in\pi A$ and $v\in B_i$, we obtain
\[
 u=\jmath_A(u\wedge v)x+(u^tx)v\in\pi B_i,
\]
contrary to $\bar u\ne0$.
Finally, for $i\ge s_t$, \eqref{eq:canonical-lattice-jordan} gives
$B_{i+1}\subset A_{i+1}\subset\pi L$, so $B_{i+1}/\pi B_i=D_i$ has
dimension at most one. The isomorphism \eqref{eq:N-exterior-quotient}
then gives $\mathcal J_{\le i+1}=\mathcal J_{\le i}$.
\end{proof}

To apply Lemma~\ref{lem:N-exterior-filtration}, put $m_i=\sum_{j>i}n_j$. Then
\begin{equation}\label{eq:N-quotient-dimension}
\dim_\kappa(B_{i+1}/\pi B_i)=m_i+\lambda_i-\lambda_{i+1}.
\end{equation}
Indeed, $\operatorname{length}_A(L/A_i)=\sum_{j\in\mathcal S}n_j(i-j)_+$, so
\eqref{eq:norm-congruence-index} gives
$\operatorname{length}_A(B_i/B_{i+1})=n-m_i+\lambda_{i+1}-\lambda_i$.
Since $B_i/\pi B_i$ has length $n$, \eqref{eq:N-quotient-dimension} follows.

The initial lattice $\mathcal J_{\le0}=\extwedge_A^2B_0$ satisfies
$v_\pi(\det \mathcal J_{\le0})=(n-1)\lambda_0$, since $A_0=L$.
Lemma~\ref{lem:N-exterior-filtration} gives $\mathcal J_L=\mathcal J_{\le s_t}$.
Applying the determinant convention to $\mathcal J_{\le0}\subset\mathcal J_L$
and using \eqref{eq:N-quotient-dimension} yields
\[
 v_\pi(\det\mathcal J_L)
 =(n-1)\lambda_0-\operatorname{length}_A(\mathcal J_L/\mathcal J_{\le0})
 =(n-1)\lambda_0-\sum_{i=0}^{s_t-1}\binom{m_i+\lambda_i-\lambda_{i+1}}2.
\]
No inclusion $\mathcal J_L\subset\extwedge_A^2L$ is needed.
Using this valuation and $v_\pi(\det\delta)=\sum_j jn_j$
in \eqref{eq:N-lattice-determinant} gives
\begin{equation}\label{eq:N-level-formula}
N=ne+\sum_{j\in\mathcal S} j n_j-(n-1)\lambda_0
+\sum_{i=0}^{s_t-1}\binom{m_i+\lambda_i-\lambda_{i+1}}2.
\end{equation}
All the binomial arguments are nonnegative integers by
\eqref{eq:N-quotient-dimension}. The sum is empty when $s_t=0$.

To evaluate the sum in \eqref{eq:N-level-formula}, we study the variation of $\lambda_i$.

\begin{lemma}\label{lem:N-variation}
For every $i\ge0$, one has $|\lambda_{i+1}-\lambda_i|\le1$.
\end{lemma}
\begin{proof}
The inclusions $\pi A_i\subset A_{i+1}\subset A_i$ give
$\pi^2\mathfrak gA_i\subset\mathfrak gA_{i+1}\subset\mathfrak gA_i\subset A$.
By the observation following \eqref{eq:norm-congruence-index},
the image of $\mathfrak gA_i$ modulo $\pi^{e+i+1}A$ has at most
$q^{\lambda_i+1}$ elements, since the reduction map
$A/\pi^{e+i+1}A\to A/\pi^{e+i}A$ has kernel of order $q$.
Hence $\lambda_{i+1}\le\lambda_i+1$.
Multiplication by $\pi^2$ identifies the image of $\mathfrak gA_i$ modulo
$\pi^{e+i-1}A$ with the image of $\pi^2\mathfrak gA_i$ modulo
$\pi^{e+i+1}A$. The former has at least $q^{\lambda_i-1}$ elements,
so $\lambda_{i+1}\ge\lambda_i-1$.
\end{proof}

\begin{lemma}\label{lem:N-gap}
For consecutive elements $r<s$ of $\mathcal S$, the sequence
$(\lambda_i)_{r\le i\le s}$ satisfies
$\lambda_r\ge\cdots\ge\lambda_k\le\cdots\le\lambda_s$
for some integer $k$ with $r\le k\le s$.
Its minimum is
\begin{equation}\label{eq:N-gap-minimum}
\min_{r\le i\le s}\lambda_i
=\left(e-\left\lfloor\frac{f_r}{2}\right\rfloor\right)_+.
\end{equation}
\end{lemma}
\begin{proof}
Since $L_j=0$ for $r<j<s$, \eqref{eq:canonical-lattice-jordan}
and \eqref{eq:canonical-scale} give $A_i=\pi^{i-r}A_r+A_s$ and
$\mathfrak sA_i=\pi^{2i-r}A+\pi^sA
=\pi^{2(i-r)}\mathfrak sA_r+\mathfrak sA_s$ for $r\le i\le s$.
Applying \cite[Lemma~2.11]{Beli2009} to the sublattices
$\pi^{i-r}A_r$ and $A_s$, and using
$2\mathfrak sA_i\subset\pi^{2(i-r)}\mathfrak wA_r+\mathfrak wA_s$, we obtain
\begin{equation}\label{eq:N-gap-norm-weight}
\begin{aligned}
\nu_i&=\min\{\nu_r+2(i-r),\nu_s\},\\
\omega_i&=\min\{\omega_r+2(i-r),\omega_s,
\max\{\nu_r+2(i-r),\nu_s\}+d(a_r/a_s)\}.
\end{aligned}
\end{equation}
By the weight parity rule following \eqref{eq:norm-group-decomposition},
\eqref{eq:norm-congruence-index} takes the form
\begin{equation}\label{eq:N-gap-index}
\lambda_i=\max\left\{0,
\left\lceil\frac{e+i-\nu_i}{2}\right\rceil,
e+i-\left\lfloor\frac{\nu_i+\omega_i}{2}\right\rfloor\right\}.
\end{equation}

The inclusions $\pi^{s-r}A_r\subset A_s\subset A_r$ give
$0\le\nu_s-\nu_r\le2(s-r)$.
Put $i_0=r+\lfloor(\nu_s-\nu_r)/2\rfloor$, so $r\le i_0\le s$.
Equation~\eqref{eq:N-gap-norm-weight} gives
$0\le\omega_{i+1}-\omega_i\le2$ for $r\le i<s$.
For $r\le i\le i_0$, $\nu_i=\nu_r+2(i-r)$, so each term
in the maximum in \eqref{eq:N-gap-index} is nonincreasing.
For $r+\lceil(\nu_s-\nu_r)/2\rceil\le i\le s$,
$\nu_i=\nu_s$, and each term is nondecreasing.
We compare the central values to find the minimum.

If $\nu_r+\nu_s$ is odd, then $i_0<s$ and $d(a_r/a_s)=0$.
Equation~\eqref{eq:N-gap-norm-weight} gives
$\nu_{i_0}=\nu_s-1$, $\nu_{i_0+1}=\nu_s$, and
$\omega_i\in\{\nu_i,\nu_i+1\}$ for $i=i_0,i_0+1$.
At these two indices, \eqref{eq:N-gap-index} reduces to
$\lambda_i=(e+i-\nu_i)_+$, whence
\[
\lambda_{i_0}=\lambda_{i_0+1}
=\bigl(e+r-\lfloor(\nu_r+\nu_s)/2\rfloor\bigr)_+.
\]
Since $f_r=\nu_r+\nu_s-2r$ by \eqref{eq:jordan-fundamental-ideal},
both assertions follow in the odd case.

If $\nu_r+\nu_s$ is even, the two ranges meet at $i_0$ and
$\nu_{i_0}=\nu_s$, so the minimum is $\lambda_{i_0}$.
Since $d(a_ra_s)=d(a_r/a_s)$,
\eqref{eq:jordan-fundamental-ideal} and \eqref{eq:N-gap-norm-weight} give
$f_r=\min\{\nu_s+\omega_{i_0}-2i_0,\ e+\nu_s-i_0\}$. Hence
\[
e-\left\lfloor\frac{f_r}{2}\right\rfloor
=\max\left\{
e+i_0-\left\lfloor\frac{\nu_s+\omega_{i_0}}2\right\rfloor,
\left\lceil\frac{e+i_0-\nu_s}{2}\right\rceil\right\}.
\]
Taking positive parts and using \eqref{eq:N-gap-index} yields
$\lambda_{i_0}=(e-\lfloor f_r/2\rfloor)_+$, proving
\eqref{eq:N-gap-minimum}.
\end{proof}

\begin{theorem}
The\label{thm:volume-exponent} integer $N$ in \cite[Theorem~3.25]{Cho} satisfies
\begin{equation}\label{eq:volume-exponent}
N=\sum_{i\in\mathcal S}\left\{
 i\frac{n_i(n_i+1)}2+e+
 (n_i-1)\left(\left\lfloor\frac{\nu_i+\omega_i}{2}\right\rfloor-i\right)
\right\}
+\sum_{\substack{i,j\in\mathcal S\\i<j}}i n_i n_j
-\sum_{\substack{i\in\mathcal S\\i<s_t}}\left(e-\left\lfloor\frac{f_i}{2}\right\rfloor\right)_+.
\end{equation}
The exponents $\nu_i,\omega_i$ are those of $A_i$ in
\eqref{eq:canonical-norm-weight-exponents}, and $f_i=v_\pi(\mathfrak f_i)$
for the ideals in \eqref{eq:jordan-fundamental-ideal}.
\end{theorem}

\begin{proof}
We evaluate the last sum in \eqref{eq:N-level-formula}.
By Lemma~\ref{lem:N-variation}, $\lambda_{i+1}-\lambda_i\in\{-1,0,1\}$, so
\[
\binom{m_i+\lambda_i-\lambda_{i+1}}2
=\binom{m_i}2+m_i(\lambda_i-\lambda_{i+1})
 +(\lambda_{i+1}-\lambda_i)_+.
\]
Summing the three terms separately, we first use $m_i=\sum_{j>i}n_j$ to obtain
$\sum_{i=0}^{s_t-1}\binom{m_i}{2}
=\sum_{j\in\mathcal S}j\binom{n_j}{2}
 +\sum_{\substack{j,k\in\mathcal S\\j<k}}j n_jn_k$.
Interchanging sums and telescoping give
$\sum_{i=0}^{s_t-1}m_i(\lambda_i-\lambda_{i+1})
=\sum_{j\in\mathcal S}n_j(\lambda_0-\lambda_j)$.

Since $A_i=L$ for $0\le i\le s_1$ and $B_{i+1}\subset B_i$,
$\lambda_0\le\cdots\le\lambda_{s_1}$.
For consecutive $r<s$ in $\mathcal S$, Lemma~\ref{lem:N-gap} gives
$\sum_{i=r}^{s-1}(\lambda_{i+1}-\lambda_i)_+
=\lambda_s-(e-\lfloor f_r/2\rfloor)_+$.
Together these give
$\lambda_0+\sum_{i=0}^{s_t-1}(\lambda_{i+1}-\lambda_i)_+
=\sum_{j\in\mathcal S}\lambda_j
-\sum_{\substack{i\in\mathcal S\\i<s_t}}\bigl(e-\lfloor f_i/2\rfloor\bigr)_+$.
Substituting these identities and \eqref{eq:N-norm-index-at-scale}
in \eqref{eq:N-level-formula} proves \eqref{eq:volume-exponent}.
\end{proof}

\section{Component groups in Jordan invariants}\label{sec:exact-component-order}\label{sec:jordan-invariants}

We compute $\beta$ in \eqref{eq:density-reduction}
by determining all relations among the classes $c_i$, $i\in\mathcal I_{\mathrm{odd}}$,
defined in Proposition~\ref{prop4a}.
Retain the Jordan splitting of Section~\ref{subsec:omeara-data};
write $c_i(L)$ to specify the lattice.

\subsection{Norm groups and canonical quotients}\label{subsec:beta-norm-groups}
\label{subsec:beta-scalar-quotients}

Choose a norm generator $\xi_j$ of $(L_j,h)$ for each $j\in\mathcal S$.
For even $n_j$, put $\delta_j^*=d((-1)^{n_j/2}\det L_j)$, where $d$ is as in
\eqref{eq:quadratic-defect} and $\det L_j$ is the Gram determinant of
$h|_{L_j}$ modulo unit squares.
Rescaling $h|_{L_j}$ by $\pi^{-j}$ multiplies this determinant by the
square $\pi^{-jn_j}$, so $\delta_j^*$ is unchanged.

\begin{lemma}\label{lem:beta-sum-norm-groups}
Let $k_j\in\Z_{\ge0}$ for $j\in\mathcal S$, and set
$M=\perp_{j\in\mathcal S}\pi^{k_j}L_j$, with the original quadratic
form restricted to these submodules. Choose $p\in\mathcal S$ minimizing
$v_\pi(\xi_p)+2k_p$. Then
\begin{equation}\label{eq:beta-scalar-norm-weight}
\begin{aligned}
v_\pi(\mathfrak nM)&=v_\pi(\xi_p)+2k_p,\\
v_\pi(\mathfrak wM)&=\min_{j\in\mathcal S}\left\{
 v_\pi(\mathfrak wL_j)+2k_j,\ v_\pi(\xi_j)+2k_j+d(\xi_j/\xi_p)\right\}.
\end{aligned}
\end{equation}
The expression for $v_\pi(\mathfrak wM)$ is independent of the choice of $p$.
\end{lemma}

\begin{proof}
Put $b_j=\pi^{2k_j}\xi_j$, a norm generator of $\pi^{k_j}L_j$.
Orthogonality and the choice of $p$ give $\mathfrak nM=\sum_j b_jA=b_pA$,
proving the first equality in \eqref{eq:beta-scalar-norm-weight}.
Since $b_p\in\mathfrak gM$, it is a norm generator of $M$.
Applying \cite[Lemma~2.11]{Beli2009} to the sublattices
$\pi^{k_j}L_j$ and their sum $M$ gives
\[
\mathfrak wM=\sum_j\pi^{2k_j}\mathfrak wL_j
             +\sum_j b_p\mathfrak d(b_j/b_p).
\]
Here the term $2\mathfrak sM$ in that formula is contained in
$\sum_j\pi^{2k_j}\mathfrak wL_j$, and
$b_p^{-1}\mathfrak d(b_pb_j)=b_p\mathfrak d(b_j/b_p)$.
Since $b_j/b_p=\pi^{2(k_j-k_p)}\xi_j/\xi_p$, \eqref{eq:quadratic-defect} gives
$v_\pi(b_p\mathfrak d(b_j/b_p))
=v_\pi(\xi_j)+2k_j+d(\xi_j/\xi_p)$.
Taking valuations proves the second equality and its independence
of $p$.
\end{proof}

For any nonzero lattice $K$ with norm and weight exponents $\nu,\omega$,
the norm group $\mathfrak gK$ contains an element of valuation $r\in\Z$
if and only if
\begin{equation}\label{eq:beta-value-indicator}
r\ge\omega\quad\text{or}\quad
(r\ge\nu\text{ and }r\equiv\nu\pmod2).
\end{equation}
Indeed, choose a norm generator $a$ of $K$.
Then $v_\pi(a)=\nu\le\omega$, since $\mathfrak wK\subset aA$.
By \eqref{eq:norm-group-decomposition}, any $0\ne c\in\mathfrak gK$ has the form
$c=az^2+y$, with $z\in A$ and $y\in\pi^\omega A$.
If $v_\pi(c)<\omega$, then $z\ne0$ and $v_\pi(c)=\nu+2v_\pi(z)$.
Conversely, $a\pi^{2m}\in\mathfrak gK$ has valuation $\nu+2m$ for $m\in\Z_{\ge0}$,
and $\pi^r\in\mathfrak wK\subset\mathfrak gK$ has valuation $r$ for $r\ge\omega$.
This proves \eqref{eq:beta-value-indicator}.

For $i\ge0$, let $X_i\subset A_i$ be the inverse image of the radical
of the symmetric bilinear form $\pi^{-i}h\bmod\pi$ on $A_i/\pi A_i$,
following the construction in \cite[Section~2.3]{Cho2015}.
Equivalently, $X_i=\{x\in A_i:h(x,A_i)\subset\pi^{i+1}A\}$.
Equation~\eqref{eq:canonical-lattice-jordan} gives the orthogonal decomposition
\begin{equation}\label{eq:beta-canonical-radical-lattice}
X_i=\left(\perp_{0\le j<i}\pi^{i-j}L_j\right)
    \perp\pi L_i\perp\left(\perp_{j>i}L_j\right).
\end{equation}
The definition of $X_i$ gives $\pi A_i\subset X_i$,
$h(X_i,A_i)\subset\pi^{i+1}A$, and
$\mathfrak sX_i\subset\pi^{i+1}A$.

\begin{lemma}\label{lem:beta-intrinsic-radical}
Let $\Theta$ be a symmetric unimodular matrix of even size $m\ge2$ over $A$.
Suppose that all diagonal entries after the first $k\in\{1,2\}$ lie in $2A$.
Write $a_j=\Theta_{jj}$, $\nu=v_\pi(a_1)<e$, and $D=(-1)^{m/2}\det\Theta$.
Let $C$ be the principal submatrix obtained by deleting the first $k$
rows and columns, with determinant $1$ if $C$ is empty.
\begin{enumerate}
\item[\textup{(a)}] If $k=1$ and $e-\nu$ is odd, then
$d(D)=e+\nu$ if and only if $v_\pi(\det C)=e$.
\item[\textup{(b)}] When $k=2$, suppose that
$\nu<\omega=v_\pi(a_2)<e$ and $\nu+\omega$ is odd.
Then $d(D)=\nu+\omega$ if and only if $\det C\in A^\times$.
\end{enumerate}
\end{lemma}

\begin{proof}
Let $\Theta_0$ be obtained from $\Theta$ by setting $a_1,\ldots,a_k$ to zero,
and let $\Theta_0[j]$ denote the matrix obtained from $\Theta_0$ by deleting
row and column $j$. Every principal submatrix of $\Theta_0$ of odd size
has determinant in $2A$, since it is alternating modulo $2A$. Expanding
in the first $k$ diagonal entries gives
\[
\det\Theta-\det\Theta_0=
\begin{cases}
a_1\det C,&k=1,\\
a_1\det\Theta_0[1]+a_2\det\Theta_0[2]+a_1a_2\det C,&k=2.
\end{cases}
\]
The right-hand side lies in $\pi A$, so $\Theta_0$ is unimodular.
Since $x^t\Theta_0x\in2A$ for every $x\in A^m$, the lattice with Gram
matrix $\Theta_0$ splits orthogonally into unimodular binary lattices
by \cite[93:15]{OMeara}. Each binary Gram matrix
$\left(\begin{smallmatrix}a&b\\b&c\end{smallmatrix}\right)$ has
$a,c\in2A$ and $b\in A^\times$, so $b^2-ac\equiv b^2\pmod{4A}$.
Hence $(-1)^{m/2}\det\Theta_0\equiv u^2\pmod{4A}$ for some $u\in A^\times$.

In \textup{(a)}, put $s=e+\nu$. Since $\det C\in2A$,
$v_\pi(a_1\det C)=\nu+v_\pi(\det C)\ge s$.
As $s<2e$, the determinant expansion and the congruence modulo $4A$
give $v_\pi(D-u^2)\ge s$, with equality if and only if
$v_\pi(\det C)=e$.

In \textup{(b)}, put $s=\nu+\omega$.
The terms $a_1\det\Theta_0[1]$ and $a_2\det\Theta_0[2]$ have valuations
at least $e+\nu$ and $e+\omega$, respectively, both greater than $s$,
whereas $v_\pi(a_1a_2\det C)=s+v_\pi(\det C)$.
Since $s<2e$, the same expansion and congruence give
$v_\pi(D-u^2)\ge s$, with equality if and only if $\det C\in A^\times$.

It remains to show that $d(D)=s$ exactly when $v_\pi(D-u^2)=s$.
In both cases $0<s<2e$, and $s$ is odd by hypothesis;
in \textup{(a)}, $e+\nu\equiv e-\nu\pmod2$.
Since $D$ is a unit, \eqref{eq:quadratic-defect} and the preceding
bound give $s\le v_\pi(D-u^2)\le d(D)$.
Thus $d(D)=s$ implies $v_\pi(D-u^2)=s$.
Conversely, assume $v_\pi(D-u^2)=s$. By the same definition, we must show
$v_\pi(D-z^2)\le s$ for every $z\in F$.
For $z\notin A^\times$, this follows from $v_\pi(D-z^2)\le0$.
For $z\in A^\times$, the valuation of $z^2-u^2$ is
$2v_\pi(z-u)$ if $v_\pi(z-u)<e$ and at least $2e$ otherwise.
Thus $v_\pi(z^2-u^2)\ne s$, and
$D-z^2=(D-u^2)-(z^2-u^2)$ gives $v_\pi(D-z^2)\le s$, as required.
\end{proof}

Retain the exponents $\nu_i,\omega_i$ of $A_i$ from
\eqref{eq:canonical-norm-weight-exponents} and put
\begin{equation}\label{eq:beta-canonical-exponents}
\nu_i'=v_\pi(\mathfrak nX_i),\qquad
\omega_i'=v_\pi(\mathfrak wX_i)\qquad(i\ge0).
\end{equation}
Lemma~\ref{lem:beta-sum-norm-groups} computes all four exponents from
\eqref{eq:canonical-lattice-jordan} and
\eqref{eq:beta-canonical-radical-lattice}.
For $A_i$, use $k_j=\max\{0,i-j\}$ for $j\in\mathcal S$ in
\eqref{eq:beta-scalar-norm-weight}; for $X_i$, increase $k_i$ by one
when $i\in\mathcal S$.
If $i\notin\mathcal S$, then $X_i=A_i$, so
$\nu_i'=\nu_i$ and $\omega_i'=\omega_i$.

For each $i\ge0$, put $E=A_i/X_i\simeq L_i/\pi L_i$, with the
nondegenerate symmetric bilinear form induced by $\pi^{-i}h\bmod\pi$,
and let $W\subset E$ be the image of $B_i$, so
$W\simeq B_i/(B_i\cap X_i)$.
Using $\lambda_i$ from \eqref{eq:norm-congruence-index}, put
\begin{equation}\label{eq:beta-mu-definition}
\mu_i=\lambda_i
 -\left\lceil\frac{(e+i-\nu_i')_+}{2}\right\rceil
 -\left\lceil\frac{(e+i-\omega_i')_+}{2}\right\rceil
 \qquad(i\ge0).
\end{equation}
By Lemma~\ref{lem:norm-linearization} at level~$0$ for
$(X_i,\pi^{-i}h)$, the subtracted ceilings sum to
$\operatorname{length}_A(X_i/(B_i\cap X_i))$.
Thus $\mu_i=\operatorname{length}_A(A_i/(B_i+X_i))
=\operatorname{codim}_E W$.
If $i\notin\mathcal S$, then $E=W=0$ and $n_i=\mu_i=0$.
Although \eqref{eq2f} gives $\overline\Lambda_i=0$ on $B_i/\pi B_i$,
$\overline Q_i$ need not vanish, so $\vb_i$ may be nonzero.

\begin{proposition}\label{prop:beta-odd-quotients}
For $0\le i\le s_t+e$, one has $0\le\mu_i\le\min\{2,n_i\}$.
The dimension of $\vb_i$ is odd if and only if at least one of the
following conditions holds:
\begin{equation}\label{eq:beta-vertex-edge-indicators}
\begin{array}{ll}
\text{(i)}&e+i\ge\omega_i'\text{ or }(e+i\ge\nu_i'\text{ and }e+i\equiv\nu_i'\pmod2);\\[2pt]
\text{(ii)}&n_i\in2\Z_{>0},\ \nu_i'>\nu_i,\ \nu_i<e+i,\
\delta_i^*=e+\nu_i-i.
\end{array}
\end{equation}
More precisely,
\[
\dim\vb_i=
\begin{cases}
2\left\lfloor\dfrac{n_i-\mu_i}{2}\right\rfloor
 +\mathbf1_{\{\textup{(i) or (ii)}\}},&\mu_i\le1,\\[4pt]
n_i-2,&\mu_i=2,\ n_i\text{ odd},\\[2pt]
n_i-3+2\mathbf1_{\{\delta_i^*=\nu_i+\omega_i-2i\}},
 &\mu_i=2,\ n_i\text{ even}
\end{cases},
\]
where $\mathbf1_{\{\ldots\}}$ denotes the indicator function.
For $i>s_t+e$, $\vb_i=0$ as noted after
\eqref{eq:canonical-lattice-jordan}.
\end{proposition}

\begin{proof}
Fix $0\le i\le s_t+e$.
By \eqref{eq:beta-mu-definition}, \eqref{eq:norm-lattice-basis}, and
$\pi A_i\subset X_i$, we have
$0\le\mu_i=\operatorname{codim}_E W\le\min\{2,n_i\}$.

The restriction of $\pi^{-i}h\bmod\pi$ to $W$ is alternating and has
the same rank $r$ as $\overline\Lambda_i$ on $\vb_i$ by \eqref{eq2f}.
Let $R=W\cap W^\perp$ be the radical of this bilinear form on $W$,
where $W^\perp$ is the orthogonal complement of $W$ in $E$.
We have $r=\dim W-\dim R$, with $r$ even and
$\dim R\le\dim W^\perp=\mu_i$.
When $\mu_i\le1$, these facts give
$r=2\lfloor(n_i-\mu_i)/2\rfloor$.
Let $\epsilon$ be the dimension of the radical of $\overline\Lambda_i$
on $\vb_i$. Then $\epsilon\in\{0,1\}$ by \cite[p.~143]{Taylor},
and $\dim\vb_i=r+\epsilon$.
We show next, for all $\mu_i$, that $\epsilon=1$ exactly when
condition~\textup{(i)} or~\textup{(ii)} holds.
This proves the parity criterion and, when $\mu_i\le1$,
the first row of the formula.

By \eqref{eq:beta-value-indicator}, condition~\textup{(i)} holds exactly when
$v_\pi(h(x))=e+i$ for some $x\in X_i$, since
$\mathfrak gX_i=h(X_i)+2\mathfrak sX_i$ and
$2\mathfrak sX_i\subset2\pi^{i+1}A$.
Such an $x$ lies in $B_i$ and satisfies $h(x,B_i)\subset\pi^{i+1}A$,
so its image in $\vb_i$ lies in the radical of $\overline\Lambda_i$
and has nonzero $\overline Q_i$-value.
Thus condition~\textup{(i)} gives $\epsilon=1$.

If condition~\textup{(i)} fails, \eqref{eq2b} gives
$B_i\cap X_i\subset Z_i$.
The quadratic form $\overline Q_i$ on $B_i/\pi B_i$ therefore descends
to $W$, and we retain this notation for the induced form.
The natural surjection $W\twoheadrightarrow\vb_i$ preserves the
bilinear forms by \eqref{eq2f}, so it maps $R$ onto the radical of
$\overline\Lambda_i$ on $\vb_i$.
Its restriction to $R$ has kernel $\ker(\overline Q_i|_R)$ by
\eqref{eq2b} and therefore induces an injection
$R/\ker(\overline Q_i|_R)\hookrightarrow\vb_i$ with this radical as image.
Thus $\epsilon=1$ exactly when $\overline Q_i|_R\ne0$.
Here $R=0$ and $\epsilon=0$ if $i\notin\mathcal S$.

We first determine $\mu_i$ when condition~\textup{(i)} fails.
No norm valuation on $A_i$ below $e+i$ has the parity of $e+i$:
multiplying a corresponding vector by a positive power of $\pi$
would give a vector of norm valuation $e+i$ in $\pi A_i\subset X_i$,
contrary to the failure of condition~\textup{(i)}.
Choose a basis $v_1,\ldots,v_n$ of $A_i$ as in
Lemma~\ref{lem:norm-linearization}.
Since any two norm valuations below $e+i$ in this basis have opposite
parity, at most one basis vector has such a valuation; if there is one,
it is $v_1$ and has norm valuation $\nu_i$.
Hence $\omega_i\ge e+i$, so $\mu_i\le1$ by
\eqref{eq:norm-lattice-basis}.

If $\nu_i<e+i$, \eqref{eq:norm-lattice-basis} gives
$\dim_\kappa A_i/(B_i+\pi A_i)=1$, while
\eqref{eq:norm-basis-congruence} gives
$B_i+\pi A_i=\{x\in A_i:v_\pi(h(x))>\nu_i\}$.
The natural surjection
$A_i/(B_i+\pi A_i)\twoheadrightarrow A_i/(B_i+X_i)$
therefore gives $\mu_i=1$ exactly when
$X_i\subset B_i+\pi A_i$, or equivalently $\nu_i'>\nu_i$.
If $\nu_i\ge e+i$, then $B_i=A_i$ and $\mu_i=0$. Thus
\[
\mu_i=1\quad\Longleftrightarrow\quad
\nu_i<e+i\ \text{ and }\ \nu_i'>\nu_i
\qquad\text{when condition \textup{(i)} fails}.
\]
The bound $\dim R\le\mu_i$ gives $R=0$ if $\mu_i=0$.
If $\mu_i=1$ and $n_i$ is odd, $\dim R=n_i-1-r$ is even and at most one,
so again $R=0$. In either case $\epsilon=0$.

Now suppose $\mu_i=2$. Then condition~\textup{(i)} holds and hence
$\epsilon=1$.
If $n_i$ is odd, $\dim R=n_i-2-r$ is odd and at most two,
so $\dim R=1$ and $\dim\vb_i=r+1=n_i-2$, as in the second row.

It remains to treat even $n_i$ with either $\mu_i=1$ and
condition~\textup{(i)} failing, or $\mu_i=2$.
We compute $\epsilon$ in the first case and $r$ in the second
from $L_i$, using Lemma~\ref{lem:beta-intrinsic-radical}.
Since $0<\mu_i\le n_i$, we have $i\in\mathcal S$.
By \eqref{eq:norm-lattice-basis} and $\pi A_i\subset X_i$,
$\mu_i\le\dim_\kappa A_i/(B_i+\pi A_i)\le2$,
with upper bound $1$ in the first case since $\omega_i\ge e+i$.
Thus $\dim_\kappa A_i/(B_i+\pi A_i)=\mu_i$, so
$B_i+X_i=B_i+\pi A_i$.
Together with $A_i=L_i+X_i$, this gives $A_i=L_i+B_i+\pi A_i$.
Nakayama's lemma applied to $A_i/(L_i+B_i)$ gives $A_i=L_i+B_i$.
The additive norm map modulo $2\pi^iA$ described after
\eqref{eq:norm-congruence-index} therefore has the same image on
$L_i$ and $A_i$.
Since $i\in\mathcal S$, \eqref{eq:canonical-scale} and the
$\pi^i$-modularity of $L_i$ give $\mathfrak sA_i=\mathfrak sL_i=\pi^iA$.
Both norm groups contain $2\pi^iA$, so equality of their images modulo this ideal
gives $\mathfrak gL_i=\mathfrak gA_i$; their weights agree by
\eqref{eq:norm-group-decomposition}.

Apply Lemma~\ref{lem:norm-linearization}
to the unimodular lattice $M=(L_i,\pi^{-i}h)$ at level~$0$,
and let $\Theta$ be its Gram matrix in the resulting basis.
Its first diagonal entry has valuation $\nu_i-i<e$; if $\mu_i=2$,
the second has valuation $\omega_i-i<e$ of opposite parity.
All diagonal entries after the first $\mu_i$ lie in $2A$.
Via the natural isomorphism $L_i/\pi L_i\simeq E$, we henceforth regard
$W$ and $R$ as subspaces of $L_i/\pi L_i$.
The residue classes of the last $n_i-\mu_i$ basis vectors form a basis
of $W$, the image of $B_0(M)=B_i\cap L_i$ in $L_i/\pi L_i$.
Let $C$ be the principal submatrix of $\Theta$ on these last vectors.
Then $C\bmod\pi$ represents $\pi^{-i}h\bmod\pi$ on $W$,
and $d((-1)^{n_i/2}\det\Theta)=\delta_i^*$ by
$d(xy^2)=d(x)$ after \eqref{eq:quadratic-defect}.

For even $n_i$ and $\mu_i=1$ with condition~\textup{(i)} failing,
the $A$-span of the last $n_i-1$ vectors of the above basis of $M$
has Gram matrix $C$.
Recall that $\epsilon=1$ exactly when $\overline Q_i|_R\ne0$,
with $\overline Q_i$ now denoting its pullback to $W\subset L_i/\pi L_i$.
Here $\dim R=n_i-1-r$ is odd and at most one, so $\dim R=1$.
To compute this restriction, lift a basis of a complement of
$R$ in $W$ to this span.
The lifts span a sublattice of rank $n_i-2$, which is the zero
lattice if $n_i=2$ and otherwise unimodular for $\pi^{-i}h$.
It splits off orthogonally from this span of rank $n_i-1$
\cite[Proposition~82:15]{OMeara}.
Let $z$ generate its rank-one orthogonal complement,
so $\bar z=z+\pi L_i$ spans $R$.

Put $c=\pi^{-i}h(z)$.
Since $z\in B_0(M)$, we have $c\in2A$ and
$\overline Q_i(\bar z)=c/2\bmod\pi$.
The orthogonal splitting gives $v_\pi(c)=v_\pi(\det C)$.
Hence $\epsilon=1$ exactly when $v_\pi(\det C)=e$.
Since $e+i-\nu_i$ is odd by the earlier argument for norm valuations
on $A_i$ below $e+i$, Lemma~\ref{lem:beta-intrinsic-radical}\textup{(a)},
with $\nu=\nu_i-i$, identifies $v_\pi(\det C)=e$ with
$\delta_i^*=e+\nu_i-i$.
Together with the criterion for $\mu_i=1$, this proves the parity
criterion \eqref{eq:beta-vertex-edge-indicators} and the first row of the formula.

Finally, for even $n_i$ and $\mu_i=2$, $R=0$ is equivalent to
$\det C\in A^\times$, hence to $\delta_i^*=\nu_i+\omega_i-2i$
by Lemma~\ref{lem:beta-intrinsic-radical}\textup{(b)}.
Otherwise $\dim R=n_i-2-r$ is positive, even and at most two,
so $\dim R=2$.
Since $\mu_i=2$ forces condition~\textup{(i)}, we have $\epsilon=1$ and
$\dim\vb_i=n_i-1-\dim R$, giving the last row.
\end{proof}

\subsection{Component relations and finite Gauss sums}
\label{subsec:beta-component-relations}

By Theorem~\ref{thm1a}, the classes $c_i$ with
$i\in\mathcal I_{\mathrm{odd}}$ generate $\pi_0(U)(\kb)$.
For $0\le i\le s_t+e-2$, define
\begin{equation}\label{eq:ell-definition}
\ell_i=\begin{cases}
1,&\text{if }\mathfrak gA_{i+1}\text{ contains an element of valuation }e+i,\\
0,&\text{otherwise}.
\end{cases}
\end{equation}
By \eqref{eq:beta-value-indicator} for $A_{i+1}$,
$\ell_i=1$ exactly when $e+i\ge\omega_{i+1}$ or
$(e+i\ge\nu_{i+1}\text{ and }e+i\equiv\nu_{i+1}\pmod2)$.

\begin{proposition}\label{prop:beta-all-relations}
The relations among $c_i$, $i\in\mathcal I_{\mathrm{odd}}$, are generated
by $c_i=c_{i+2}$ whenever $\ell_i=1$.
\end{proposition}
The proof is given in Section~\ref{subsec:gauss-component-relations}.
Lemma~\ref{lem:beta-rescaling-relations} gives the relations by rescaling
reflections. A further relation would yield an integral isometry by
unramified descent (Lemma~\ref{lem:auxiliary-plane-twist}), contradicted
by opposite nonzero Gauss sums (Lemmas~\ref{lem:gauss-binary-sign}
and~\ref{lem:gauss-nonvanishing}).

\begin{lemma}\label{lem:beta-rescaling-relations}
If $\ell_i=1$, then $i,i+2\in\mathcal I_{\mathrm{odd}}$ and $c_i=c_{i+2}$.
\end{lemma}
\begin{proof}
By \eqref{eq:ell-definition}, $\mathfrak gA_{i+1}$ contains an element
of valuation $e+i$.
Since $\mathfrak gA_{i+1}=h(A_{i+1})+2\mathfrak sA_{i+1}$ and
$2\mathfrak sA_{i+1}\subset2\pi^{i+1}A$, there is $w\in A_{i+1}$
with $v_\pi(h(w))=e+i$.
The definitions in \eqref{eq1a} give $w\in B_i$, $\pi w\in B_{i+2}$,
and $h(w)/(2\pi^i)=h(\pi w)/(2\pi^{i+2})\in A^\times$.
Also $h(w,B_i)\subset\pi^{i+1}A$ since $w\in A_{i+1}$, and
$h(\pi w,B_{i+2})\subset\pi^{i+3}A$ since $B_{i+2}\subset A_{i+2}$.
Thus $w+Z_i$ and $\pi w+Z_{i+2}$ lie in the radicals of
$\overline\Lambda_i$ on $\vb_i$ and $\overline\Lambda_{i+2}$ on
$\vb_{i+2}$, respectively, and
$\overline Q_i(w+Z_i),\overline Q_{i+2}(\pi w+Z_{i+2})\ne0$.
By \cite[p.~143]{Taylor}, $\vb_i$ and $\vb_{i+2}$ have odd dimension.
Since $r_w=r_{\pi w}$, Proposition~\ref{prop4a} gives $c_i=c_{i+2}$.
\end{proof}

For $s\ge0$, let $\mathbb H_s$ be the rank-two $A$-lattice with Gram
matrix $\left(\begin{smallmatrix}0&\pi^s\\\pi^s&0\end{smallmatrix}\right)$.

Choose $\tau\in A$ with
$\operatorname{Tr}_{\kappa/\F_2}(\bar\tau)=1$ and put $\Delta=1+4\tau$.
The polynomial $X^2+X-\tau$ has irreducible reduction, since
$\operatorname{Tr}_{\kappa/\F_2}(t^2+t)=0$ for every $t\in\kappa$.
Its discriminant $\Delta$ is a unit. For a root $\theta$ of this polynomial,
$A^{(2)}:=A[\theta]$ is therefore the ring of integers of the unramified
quadratic extension of $F$. Its nontrivial $A$-automorphism $\sigma$
satisfies $\sigma(\theta)=-1-\theta$.

In the hyperbolic basis $u_i,v_i$ of $\mathbb H_i$, define
$\mathbb H_i^\tau$ by the symmetric bilinear form $h_i^\tau$ with norm
\begin{equation}\label{eq:gauss-binary-twist}
h_i^\tau(au_i+bv_i)=2\pi^i\bigl(ab+\tau(a+b)^2\bigr)\qquad(a,b\in A).
\end{equation}
Its Gram matrix is
$\pi^i\left(\begin{smallmatrix}2\tau&1+2\tau\\1+2\tau&2\tau\end{smallmatrix}\right)$,
with determinant $-\Delta\pi^{2i}$.

We use Gauss sums to distinguish these planes.
O'Meara \cite{OMeara1957} used Gauss sums to study local integral
quadratic forms; the sign comparison for split and nonsplit binary
planes over $\Z_2$ appears in
\cite[proof of Theorem~1.2, p.~269]{BayerNart1989}.

For $m\ge1$, an additive character
$\chi:A/\pi^mA\to\mathbb C^\times$ is \emph{primitive} if it is
nontrivial on $\pi^{m-1}A/\pi^mA$. We also write $\chi$ for its pullback
to $A$. For an integral quadratic lattice $(M,h_M)$, we use the
quadratic Gauss sum, normalized here as an average:
\begin{equation}\label{eq:finite-gauss-sum}
\mathcal G_\chi(M)=\frac{1}{|M/\pi^mM|}
   \sum_{x\in M/\pi^mM}\chi(h_M(x)).
\end{equation}
The summand is well defined since $h_M$ is integral, and the sum is
invariant under $A$-isometries and multiplicative under orthogonal sums
\cite[Section~1.1, p.~206]{Turaev1998}.

\begin{lemma}\label{lem:gauss-binary-sign}
Let $j\ge0$ and let $\chi:A/\pi^{e+j+1}A\to\mathbb C^\times$ be primitive.
Then
\begin{equation}\label{eq:gauss-binary-sign}
\mathcal G_\chi(\mathbb H_j)=q^{-1},\qquad
\mathcal G_\chi(\mathbb H_j^\tau)=-q^{-1}.
\end{equation}
For $i>j$, both $\mathcal G_\chi(\mathbb H_i)$ and
$\mathcal G_\chi(\mathbb H_i^\tau)$ equal $1$.
\end{lemma}
\begin{proof}
The additive character $\chi_\kappa(\bar c)=\chi(2\pi^j c)$ of $\kappa$ is nontrivial.
The sums at level $j$ are
\[
q^{-2}\sum_{a,b\in\kappa}\chi_\kappa(ab),\qquad
q^{-2}\sum_{a,b\in\kappa}\chi_\kappa\bigl(ab+\bar\tau(a+b)^2\bigr).
\]
Every $t\in\kappa^\times$ has a unique square root in $\kappa$.
For either displayed binary form $P:\kappa^2\to\kappa$, the map
$(a,b)\mapsto(\sqrt t\,a,\sqrt t\,b)$ bijects $P^{-1}(1)$ and
$P^{-1}(t)$, since $P(\sqrt t\,a,\sqrt t\,b)=tP(a,b)$.
Since $\sum_{t\in\kappa^\times}\chi_\kappa(t)=-1$, summing over the fibers gives
$\sum_{a,b\in\kappa}\chi_\kappa(P(a,b))
=|P^{-1}(0)|-|P^{-1}(1)|$, independent of the nontrivial character.
These binary forms are split and nonsplit, respectively, by the trace
condition on $\bar\tau$.
For the canonical trace character
$t\mapsto(-1)^{\operatorname{Tr}_{\kappa/\F_2}(t)}$,
\cite[Theorem~3, p.~255]{Carlitz1969} gives
$q^{-1}$ and $-q^{-1}$ for the displayed averages.
For $i>j$, both norm polynomials take values in
$2\pi^iA\subset\pi^{e+j+1}A$, so both Gauss sums equal $1$.
\end{proof}

\begin{lemma}\label{lem:gauss-nonvanishing}
Let $r\ge1$. If $\mathfrak gA_r(L)$ contains no element of valuation
$e+r-1$, then there is a primitive character
$\chi:A/\pi^{e+r}A\to\mathbb C^\times$ with $\mathcal G_\chi(L)\ne0$.
\end{lemma}
\begin{proof}
Put $m=e+r$, and let $\mathcal N_r$ be the image of
$\mathfrak gA_r(L)$ in the additive group $A/\pi^mA$.
By hypothesis,
$\mathcal N_r\cap(\pi^{m-1}A/\pi^mA)=0$, so the quotient map embeds
$\pi^{m-1}A/\pi^mA$ in $(A/\pi^mA)/\mathcal N_r$.
Extending a nontrivial character of this subgroup to the finite abelian
quotient and pulling it back to $A/\pi^mA$ gives a primitive character
$\chi$ trivial on $\mathcal N_r$.

For $z\in L$, primitivity implies that $\chi$ is trivial on the ideal
$2h(z,L)$ exactly when $z\in A_r(L)$, by \eqref{eq1a}.
Character orthogonality therefore gives
$\sum_{\bar y\in K}\chi(2h(y,z))=
\begin{cases}
|K|,&\bar z\in A_r(L)/\pi^mL,\\
0,&\bar z\notin A_r(L)/\pi^mL
\end{cases}$.
Here $K=L/\pi^mL$ and $\bar x=x+\pi^mL$ for $x\in L$.
Since $h(A_r(L))\subset\mathfrak gA_r(L)$, our choice of $\chi$ gives
$\chi(h(z))=1$ for $z\in A_r(L)$.
Expanding $|\mathcal G_\chi(L)|^2$ and reindexing the resulting
double sum by $\bar z=\bar x-\bar y$, we obtain
\[
|\mathcal G_\chi(L)|^2
=\frac{1}{|K|^2}\sum_{\bar x,\bar y\in K}
 \chi(h(x))\overline{\chi(h(y))}
=\frac{1}{|K|^2}\sum_{\bar y,\bar z\in K}
 \chi(h(z)+2h(y,z))
=\frac{|A_r(L)/\pi^mL|}{|K|}>0.\qedhere
\]
\end{proof}

\subsection{Unramified twists and the component formula}
\label{subsec:gauss-component-relations}

\begin{lemma}\label{lem:beta-hyperbolic-extension}
Let $M=L\perp\mathbb H_s$ with $s\ge0$, and write $U_L,U_M$ for the
corresponding reduced kernels defined by \eqref{eq1b}.
Then $\mathcal I_{\mathrm{odd}}(M)=\mathcal I_{\mathrm{odd}}(L)$.
Extension of isometries by the identity on $\mathbb H_s$ induces a
homomorphism $\pi_0(U_L)(\kb)\to\pi_0(U_M)(\kb)$ sending $c_i(L)$ to
$c_i(M)$ for every $i\in\mathcal I_{\mathrm{odd}}(L)$.
\end{lemma}
\begin{proof}
Write $h_M$ for the form on $M$.
By \eqref{eq1a},
$B_i(M)=B_i(L)\perp\pi^{\max\{0,i-s\}}\mathbb H_s$.
On the second summand, the polynomial $h_M/(2\pi^i)$ is
$\pi^{|i-s|}ab$ in the scaled hyperbolic basis.
Its reduction is zero for $i\ne s$ and hyperbolic for $i=s$.
Hence $\vb_i(M)\simeq\vb_i(L)$ for $i\ne s$, while
$\vb_s(M)$ is the orthogonal sum of $\vb_s(L)$ and a hyperbolic plane.
Thus $\mathcal I_{\mathrm{odd}}(M)=\mathcal I_{\mathrm{odd}}(L)$.

Extension by the identity defines a morphism from the smooth integral model
attached to $L$ to the naive integral isometry scheme of $M$, which lifts
uniquely to a homomorphism between the smooth integral models by \eqref{eq2a}.
Let $f$ be the induced homomorphism on geometric component groups.

For $i\in\mathcal I_{\mathrm{odd}}(L)$, choose
$w_i\in B_i(L)$ with $h(w_i)/(2\pi^i)\in A^\times$.
Since $w_i\in B_i(M)$ and $h_M(w_i)=h(w_i)$, its reflection in $L$
and its extension to $M$ have classes $c_i(L)$ and $c_i(M)$,
respectively, by Proposition~\ref{prop4a}.
Hence $f(c_i(L))=c_i(M)$.
By \eqref{eq5b} and Theorem~\ref{thm1a}, these classes generate
the subgroups $\pi_0(U_L)(\kb)$ and $\pi_0(U_M)(\kb)$, respectively,
so $f$ restricts to the asserted homomorphism.
\end{proof}

\begin{lemma}\label{lem:auxiliary-plane-twist}
Let $T\subset\mathcal I_{\mathrm{odd}}$, and put
$M=L\perp\perp_{i\in T}\mathbb H_i$ and
$M^\tau=L\perp\perp_{i\in T}\mathbb H_i^\tau$.
If $\prod_{i\in T}c_i(L)=1$, then $M^\tau\simeq_A M$.
\end{lemma}
\begin{proof}
The case $T=\varnothing$ is immediate.
Retain $\tau,\theta,\Delta,A^{(2)}$, and $\sigma$ from the construction
following Lemma~\ref{lem:beta-rescaling-relations}.
We use the common underlying $A$-module of $M$ and $M^\tau$,
and write $h_M$ for the form on $M$.
For $i\in T$, retain the hyperbolic basis $u_i,v_i$ of $\mathbb H_i$
used in \eqref{eq:gauss-binary-twist}.
The reflection $r_{u_i+v_i}$ with respect to $h_M$ sends
$au_i+bv_i$ to $-bu_i-av_i$ for $a,b\in A$ and fixes
$L\perp\perp_{j\in T\setminus\{i\}}\mathbb H_j$ pointwise.
Hence $r_{u_i+v_i}\in\OO(M,h_M)$.
These reflections commute, so their product
$r_T:=\prod_{i\in T}r_{u_i+v_i}$ lies in $\OO(M,h_M)$ and satisfies $r_T^2=I$.

We also write $h_M,r_T$ for their scalar extensions to $A^{(2)}$.
It suffices to find an $A^{(2)}$-isometry
$P:M^\tau\otimes_A A^{(2)}\to M\otimes_A A^{(2)}$
and $g\in\OO(M\otimes_A A^{(2)},h_M)$ such that
\[
\sigma(P)=r_TP,\qquad \sigma(g)r_T=g.
\]
Indeed, $\sigma(gP)=\sigma(g)\sigma(P)=\sigma(g)r_TP=gP$,
so $gP$ descends to the required $A$-isometry.

To construct $P$, set $P=(1+\theta)I-\theta r_T$ on $M\otimes_A A^{(2)}$.
It is the identity on $L\otimes_A A^{(2)}$ and has matrix
$P_0=\left(\begin{smallmatrix}1+\theta&\theta\\
\theta&1+\theta\end{smallmatrix}\right)$
on each $\mathbb H_i\otimes_A A^{(2)}$ in the basis $u_i,v_i$.
Since $\theta^2+\theta=\tau$,
\[
P_0^t\begin{pmatrix}0&1\\1&0\end{pmatrix}P_0
=\begin{pmatrix}2\tau&1+2\tau\\1+2\tau&2\tau\end{pmatrix}.
\]
Moreover, $\det P_0=1+2\theta$ and $(\det P_0)^2=\Delta\in A^\times$,
so $P$ is invertible over $A^{(2)}$.
By \eqref{eq:gauss-binary-twist}, $P$ is the required isometry, and
$\sigma(P)=-\theta I+(1+\theta)r_T=r_TP$.

To construct $g$, we use the component relation
$\prod_{i\in T}c_i(L)=1$ and Lang's theorem.
Let $\G_M$ be the smooth integral model attached to $M$,
with special fiber $\Gt_M$.
By \eqref{eq2c}, we regard the integral isometry $r_T$ as an element of $\G_M(A)$.
By successive applications of Lemma~\ref{lem:beta-hyperbolic-extension},
the hypothesis gives $\prod_{i\in T}c_i(M)=1$.
For each $i\in T$, we have $u_i+v_i\in B_i(M)$ and
$h_M(u_i+v_i)/(2\pi^i)=1$.
Proposition~\ref{prop4a} therefore gives
$[r_T]=\prod_{i\in T}c_i(M)=1$, so
$\bar r_T\in\Gt_M^\circ(\kappa)$.

Since $\sigma(r_T)=r_T$ and $r_T^2=I$, the standard
$\sigma$-semilinear action on $(\G_M)_{A^{(2)}}$, followed by right
translation by $r_T$, defines a descent datum, written
$g\mapsto\sigma(g)r_T$ on $A^{(2)}$-points.
Let $\mathcal P$ be the descended smooth affine $A$-scheme.
On the special fiber, this datum preserves
$(\Gt_M^\circ)_{\F_{q^2}}$, since $\bar r_T\in\Gt_M^\circ(\kappa)$.
Its restriction descends to a $\Gt_M^\circ$-torsor in
$\mathcal P_\kappa$, with action induced by left multiplication.
By Lang's theorem \cite[Corollary~17.98]{Milne}, this torsor has a
$\kappa$-point. Smoothness of $\mathcal P$ and the henselian property
of $A$ lift this point to $\mathcal P(A)$
\cite[Section~2.3, Proposition~5]{BLR}.
The corresponding $g\in\G_M(A^{(2)})$ is an integral isometry of
$M\otimes_A A^{(2)}$ by \eqref{eq2c} and satisfies
$\sigma(g)r_T=g$, as required.
\end{proof}

\begin{proof}[Proof of Proposition~\ref{prop:beta-all-relations}]
Lemma~\ref{lem:beta-rescaling-relations} gives the stated relations.
Consider the graph on $\mathcal I_{\mathrm{odd}}$ with edges
$\{i,i+2\}$ for $\ell_i=1$.
Its connected components are paths, possibly single vertices.
Let $J$ consist of the greatest vertex in each component.
The edge relations identify the generators in each component.
Since $\pi_0(U)(\kb)$ is an elementary abelian $2$-group by
Theorem~\ref{thm1a}, it remains to prove that the classes
$c_j$, $j\in J$, are linearly independent over $\F_2$.

Suppose that $\prod_{i\in T}c_i=1$ for a nonempty subset $T\subset J$,
and put $j=\min T$.
We first show that $\mathfrak gA_{j+1}(L)$ contains no element
of valuation $e+j$.
If $j\le s_t+e-2$, maximality of $j$ in its component gives $\ell_j=0$,
so the assertion follows from \eqref{eq:ell-definition}.
Otherwise $\ell_j$ is undefined and $j+1\ge s_t+e>s_t$, so
\eqref{eq:canonical-lattice-jordan} gives
$\mathfrak gA_{j+1}(L)\subset\mathfrak sA_{j+1}(L)
=\pi^{2j+2-s_t}A\subset\pi^{e+j+1}A$.

Applying Lemma~\ref{lem:gauss-nonvanishing} with $r=j+1$, we obtain
a primitive character $\chi:A/\pi^{e+j+1}A\to\mathbb C^\times$
with $\mathcal G_\chi(L)\ne0$.
By Lemma~\ref{lem:auxiliary-plane-twist}, the lattices
$M:=L\perp\perp_{i\in T}\mathbb H_i$ and
$M^\tau:=L\perp\perp_{i\in T}\mathbb H_i^\tau$ are $A$-isometric.
Since $j=\min T$, multiplicativity and
Lemma~\ref{lem:gauss-binary-sign} give
\[
\mathcal G_\chi(M)=q^{-1}\mathcal G_\chi(L)
=-\mathcal G_\chi(M^\tau)\ne0,
\]
contradicting isometry invariance.
\end{proof}

By Theorem~\ref{thm1a} and Proposition~\ref{prop:beta-all-relations},
$\beta$ is the number of connected components of the graph in the
preceding proof. Since each component is a path, we obtain the
following formula.

\begin{theorem}\label{thm:exact-component-order}
The integer $\beta$ in Theorem~\ref{thm1a} satisfies
\begin{equation}\label{eq:exact-beta}
\beta=\#\mathcal I_{\mathrm{odd}}
       -\sum_{i=0}^{s_t+e-2}\ell_i.
\end{equation}
Here $\mathcal I_{\mathrm{odd}}$ is determined by
Proposition~\ref{prop:beta-odd-quotients}, and $\ell_i$ is defined by
\eqref{eq:ell-definition}; the sum is empty if $s_t+e<2$.
\end{theorem}

\section{The local density formula}\label{sec:local-density}\label{sec:local-densities}
\label{subsec:local-density-formula}\label{subsec:residual-data}

Retain $r_i$, $\varepsilon_i$, and $P_a(q)$ from
Section~\ref{subsec:intro-results}.
Proposition~\ref{prop:beta-odd-quotients} determines $r_i$.
For $i\in\mathcal I_{\mathrm{ev}}$, choose a symplectic basis
$(\bar e_1,\bar f_1,\ldots,\bar e_{r_i},\bar f_{r_i})$ of
$(\vb_i,\overline\Lambda_i)$. The Arf invariant gives
$\varepsilon_i=(-1)^{\operatorname{Tr}_{\kappa/\F_2}
(\sum_{j=1}^{r_i}\overline Q_i(\bar e_j)\overline Q_i(\bar f_j))}$;
see \cite[Satz~5]{Arf1941} and \cite[(11.3), pp.~138--139]{Taylor}.

Since $H_i(\kappa)=\OO(\vb_i,\overline Q_i)(\kappa)$ and
$\dim H_i=\binom{\dim\vb_i}{2}$ (with $H_i=1$ when $\dim\vb_i=1$,
and otherwise by \cite[Theorem~C.2.11 and Remark~C.2.12]{Conrad}),
the order formulas \cite[p.~141]{Taylor} give
\[
q^{-\dim H_i}\#H_i(\kappa)=
\begin{cases}
2(1-\varepsilon_iq^{-r_i})P_{r_i-1}(q),
 &i\in\mathcal I_{\mathrm{ev}},\\
P_{r_i}(q),&i\in\mathcal I_{\mathrm{odd}}.
\end{cases}
\]
Substitution in \eqref{eq:density-reduction} gives the following formula.

\begin{theorem}\label{thm:local-density-invariants}
With $N$ and $\beta$ as in Theorems~\ref{thm:volume-exponent}
and~\ref{thm:exact-component-order}, the local density is
\begin{equation}\label{eq:local-density-invariants}
\beta_L=2^{\beta+\#\mathcal I_{\mathrm{ev}}-1}q^N
\prod_{i\in\mathcal I_{\mathrm{ev}}}
 (1-\varepsilon_iq^{-r_i})P_{r_i-1}(q)
\prod_{i\in\mathcal I_{\mathrm{odd}}}P_{r_i}(q).
\end{equation}
\end{theorem}

For $n=1$, we have $H=1$, $\beta=1$, and $N=e+v_\pi(\det\delta)$,
so \eqref{eq:local-density-invariants} reduces to
$\beta_L=q^{e+v_\pi(\det\delta)}$.

\begin{remark}\label{rem:finite-input}
Fix $A$ and $\pi$. For each $j\in\mathcal S$, let $C_j$ be a
unimodular Gram matrix of $(L_j,\pi^{-j}h)$.
The classes $C_j\bmod4A$, together with the exact integers $j,n_j$,
determine $\beta$, $N$, the isometry classes of the canonical
quadratic spaces $(\vb_i,\overline Q_i)$, and the local density.
Here $A/4A$ retains the image of $\pi$ and its quotient map to
$\kappa$.
For $0\le i\le s_t+e$, \eqref{eq:canonical-lattice-jordan} fixes
$A_i$ in Jordan coordinates, and the matrix of $\pi^{-i}h$ in
that basis is
\begin{equation}\label{eq:finite-input-normalized-matrix}
\perp_{j\in\mathcal S}\pi^{|j-i|}C_j.
\end{equation}
Changing the symmetric lifts of $C_j\bmod4A$ changes this matrix
by an element of $4\Mat_n(A)$.
Since $4A\subset2\pi A$, this preserves $B_i$ in \eqref{eq1a}
and the quadratic form $h/(2\pi^i)\bmod\pi$ on $B_i/\pi B_i$,
hence $(\vb_i,\overline Q_i)$ and the lengths
$\lambda_i=\operatorname{length}_A(A_i/B_i)$.
These lengths determine $N$ through \eqref{eq:N-level-formula}.

The reductions of these matrices modulo $2A$ determine the indicators
$\ell_i$, $0\le i\le s_t+e-2$, in \eqref{eq:ell-definition}.
Since $2\mathfrak sA_{i+1}\subset2\pi^{i+1}A$, we have
$\ell_i=1$ precisely when $\pi^{-(i+1)}h$ on $A_{i+1}$
represents a value of valuation $e-1$.
Theorem~\ref{thm:exact-component-order} determines $\beta$, and
Theorem~\ref{thm:local-density-invariants} then gives the density.
The resulting invariants and the local density are independent of
the chosen lifts, bases, and Jordan splitting.
\end{remark}

\begin{remark}\label{rem:known-density-formulas}
For $e=1$, Theorem~\ref{thm:local-density-invariants} recovers
\cite[Theorem~5.2]{Cho2015} with the same normalization.
With $\pi=2$, the canonical quadratic quotients, their isometry actions,
and $N$ agree, while our $\beta$ equals the sum of $\alpha$ and $\beta$
in \cite[Lemma~4.2]{Cho2015}.

For $e>1$ and $L$ unimodular of odd rank $n\ge3$, our formula
recovers \cite[Theorem~4.6]{Cho} with $s=\omega_0$.
Here $N=e+(n-1)\lfloor\omega_0/2\rfloor$,
$\beta=1+\mathbf1_{\{\omega_0<e\}}$, and $H_i=1$ for $i>0$.
The space $(\vb_0,\overline Q_0)$ agrees with that of
\cite[Section~4.3]{Cho}.

In rank two, let $\beta_{\mathrm{IK}}$ denote the density in
Ikeda--Katsurada's appendix to \cite{Cho2020}, and let
$\gamma_{\mathrm{He}}$ denote the density in
\cite[Theorem~7.8]{He2026}.
In our notation, the second case of part~(ii) requires the additional
condition $v_\pi(\det\delta)>2v_\pi(\mathfrak nL)-2e$.
For the same form $h$, the normalizations give
$\beta_L=q^{-e}\beta_{\mathrm{IK}}(L,h)
=\gamma_{\mathrm{He}}(L,L)$
\cite[Remark~2.1(3)]{Cho2020}
\cite[pp.~36--37]{He2026}.
Put $\nu=v_\pi(\mathfrak nL)$. By \cite[Proposition~A.1]{Cho2020},
$(L,\pi^{-\nu}h)$ is weakly equivalent to the norm form on
$A+\pi^f\mathcal O_E$ for a quadratic \'etale $F$-algebra $E$ and
an integer $f\ge0$.
Unit scaling preserves the density, while scaling a binary form by
$\pi^\nu$ multiplies it by $q^{3\nu}$.
Thus Theorem~\ref{thm:local-density-invariants} recovers
\cite[Proposition~A.6]{Cho2020} in the form
\[
\beta_L=q^{3\nu-e}\,
\beta_{\mathrm{IK}}\bigl(A+\pi^f\mathcal O_E,\operatorname{N}_{E/F}\bigr).
\]

For $L$ unimodular, \eqref{eq:N-level-formula} gives
$N=e+(n-1)\lfloor(\nu_0+\omega_0)/2\rfloor$.
If $L$ has rank three or four and no nonzero even unimodular
sublattice, then $\beta=2$ and all residual group factors are $1$.
Hence $\beta_L=2q^{e+(n-1)\lfloor(\nu_0+\omega_0)/2\rfloor}$,
recovering \cite[Theorems~3.1--3.2]{Wang2017};
in rank three, $\nu_0=0$ and $\omega_0<e$ is odd.
Wang's normalization \cite[Definition~2.2]{Wang2017}
is exactly \eqref{eq:bilinear-density-definition}.

If $\mathfrak nL_j=2\pi^jA$ for every $j\in\mathcal S$, our formula
recovers Pfeuffer's product formula
\cite[Satz~1 and Hilfssatz~8]{Pfeuffer1971}, as stated in
\cite[Theorem~3.8]{Lorch2019}.
Indeed, $B_i=A_i$ for every $i\ge0$ and $\beta=0$.
\end{remark}
\begin{remark}\label{rem:kirschmer-comparison}
Kirschmer's local density \cite[Definition~4.2.2]{Kirschmer2016} has the
normalization \eqref{eq:bilinear-density-definition}, but the formulas in
\cite[Section~4.4]{Kirschmer2016} use the relative local factor
$\lambda'(L)=\lambda(L)/\lambda(M)$, where $\lambda$ denotes the local
mass factor and $M$ is a $2A$-maximal lattice in $(V,h)$.
For even rank $n=2r$, \cite[Definition~4.2.6]{Kirschmer2016} gives
\[
 \lambda(L)\beta_L
 =q^{((2r+1)D_L-(2r-1)d_{\Delta_L})/2+2re}
  (1-\chi_L q^{-r})P_{r-1}(q),
\]
where $D_L=v_\pi(\det\delta)$, $d_{\Delta_L}$ is the discriminant exponent
of the quadratic \'etale algebra defined by
$\Delta_L=(-1)^r\det\delta$, and $\chi_L=1,-1,0$ according as that
algebra is split, unramified nonsplit, or ramified.
The factor $\lambda(M)$ uses the Witt invariant of $(V,2h)$,
as in \cite[Theorem~4.4.1]{Kirschmer2016}.
With these normalizations, Theorems~4.4.4, 4.4.6, and~4.4.9 of
\cite{Kirschmer2016} seem to agree with Theorem~\ref{thm:local-density-invariants}.
However, the displayed expression in \cite[Theorem~4.4.10]{Kirschmer2016}
gives an incorrect relative local factor for the following rank-four lattice.

Let $F=\Q_2(\pi)$ with $\pi^3=2$, and let $L$ have Gram matrix
$\left(\begin{smallmatrix}1&1\\1&4\end{smallmatrix}\right)
\perp\left(\begin{smallmatrix}\pi&1\\1&0\end{smallmatrix}\right)$.
Its norm and weight exponents are $0$ and $1$; its Gram
determinant is $-3$, of quadratic-defect exponent $6$.
Its nonzero canonical spaces $\vb_0,\ldots,\vb_3$ are
one-dimensional, and the component graph has edges $\{0,2\}$ and
$\{1,3\}$. Thus $N=3$ and $\beta=2$, so
Theorem~\ref{thm:local-density-invariants} gives $\beta_L=16$.

In Kirschmer's notation
\cite[Proposition~3.3.11 and Remark~3.3.12]{Kirschmer2016},
$L$ has type \textup{(IIIa)}, with
$\omega(V,h)=1$ and $\omega(V,2h)=-1$.
Thus $\lambda(M)=5/2$ and
$\lambda(L)\beta_L=2^{12}(1-2^{-4})=3840$, whence
$\lambda(L)=240$ and $\lambda'(L)=96$.
The fifth branch of Theorem~4.4.10 gives
$\lambda'(L)=240$, hence $\lambda(L)=600$ and $\beta_L=32/5$,
whereas our formula gives $\beta_L=16$.

For the following global lattice, whose dyadic completion is
isometric to $L$, \texttt{LocalFactor} in Magma V2.30-1 returns the
same incorrect local mass factor $600$.
Take $K=\Q(a)$ with $a^3-8a^2+8a-2=0$
and let $h_\Lambda$ be the form on $\Lambda=\mathcal O_K^4$ with Gram matrix
\[
 I_2\perp\begin{pmatrix}a&1\\1&8a-a^2\end{pmatrix}.
\]
This lattice is totally positive definite.
At the unique dyadic prime $\mathfrak p$, we have $K_{\mathfrak p}\simeq F$.
Under this identification, $\Lambda_{\mathfrak p}\simeq_A L$:
both lattices have Gram matrix
$I_2\perp\left(\begin{smallmatrix}\pi&1\\1&-\pi^2\end{smallmatrix}\right)$
in suitable $A$-bases.
Hence our formula gives $\beta_{\Lambda_{\mathfrak p}}=16$,
and the normalization identity above yields the dyadic local mass factor
$\lambda(\Lambda_{\mathfrak p})=3840/\beta_{\Lambda_{\mathfrak p}}=240$.

To evaluate the remaining factors in the mass formula, let $\chi$
be the nontrivial character of $\operatorname{Gal}(E/K)$,
where $E=K(\sqrt{8a-3})=K(\sqrt{37})$ is the normal closure of $K$.
Siegel's formula \cite[(15) and Table~1, pp.~59--60]{Zagier1976} gives $\zeta_K(-1)=-1/3$,
and the Artin factorization for $E/\Q$ gives $L_K(\chi,-1)=-40$.
The only nontrivial odd local mass factor is $1/2$ at the prime
$(8a-3)$ of norm $37$ \cite[Lemma~4.2.9]{Kirschmer2016}.
The mass formula \cite[Proposition~4.2.7(2)]{Kirschmer2016} therefore gives
\[
 \operatorname{mass}(\Lambda)
 =2^{-6}|\zeta_K(-1)|\,|L_K(\chi,-1)|\cdot\frac12
  \cdot\frac{3840}{\beta_{\Lambda_{\mathfrak p}}}=25.
\]

Neighbor enumerations of the genus of $(\Lambda,2h_\Lambda)$
in Magma V2.30-1 \cite{BosmaCannonPlayoust1997} and in an independent
implementation using PARI/GP~2.17.2 \cite{PARI2025} give $92$ isometry classes,
with automorphism-group orders $2,4,8,16,32$ occurring
$28,32,20,4,8$ times, respectively.
Dividing these forms by $2$ gives distinct classes in the genus of
$\Lambda$ with the same automorphism groups.
Their weighted sum is $28/2+32/4+20/8+4/16+8/32=25$,
so these classes exhaust the genus.

In Magma V2.30-1, \texttt{Mass} applied to
$(\Lambda,2h_\Lambda)$ returns the incorrect value $125/2$.
Replacing Magma's dyadic local mass factor $600$ with the corrected
value $240$ obtained from our density formula gives the correct
mass $25$.
\end{remark}

\section*{AI methodology}
The authors used ChatGPT (OpenAI, GPT-6 Astra) to assist with the proof of
Theorem~\ref{thm:intro-structure}, the derivation of the formulas for
$N$ and $\beta$, and computational checks. It was also used for
literature searches, comparison with prior work, and drafting
and revision. The authors have checked the mathematical arguments,
computations, and references.

\end{document}